\documentclass[10pt]{amsart}

\usepackage{amsmath, amsfonts, amssymb, amsthm}
\usepackage{mathrsfs}
\usepackage{mathtools}

\usepackage{tikz}
\usepackage{tikz-cd}
\usepackage{graphicx}
\usepackage{xcolor}

\usepackage[a4paper, margin=1in, marginparwidth=2cm,
            marginparsep=0.2cm]{geometry}

\usepackage{hyperref}
\usepackage{cleveref}

\newcommand{\C}{\mathbb C}
\newcommand{\GL}{\mathrm{GL}}
\newcommand{\F}{\mathbb F}
\newcommand{\Z}{\mathbb Z}
\newcommand{\Hom}{\mathrm{Hom}}
\newcommand{\Irr}{\mathrm{Irr}}
\newcommand{\Ind}{\mathrm{Ind}}
\newcommand{\Res}{\mathrm{Res}}
\newcommand{\Inf}{\mathrm{Inf}}
\newcommand{\Tra}{\mathrm{Tra}}
\newcommand{\End}{\mathrm{End}}
\newcommand{\Proj}{\mathrm{Proj}}

\newtheorem{definition}{Definition}[subsection]
\newtheorem{theorem}[definition]{Theorem}
\newtheorem{lemma}[definition]{Lemma}
\newtheorem{corollary}[definition]{Corollary}
\newtheorem{remark}[definition]{Remark}
\newtheorem{example}[definition]{Example}
\newtheorem{question}[definition]{Question}

\title{An Introduction to Projective Representations of Groups}
\author{Sumana Hatui \and Pooja Singla}

\begin{document}
\begin{abstract}
These notes provide an introduction to the theory of projective representations
of finite groups. For simplicity, we work primarily over the field $\mathbb{C}$
of complex numbers, although many of the results remain valid over any
algebraically closed field $\mathbb{F}$ with $\mathrm{char}(\mathbb{F}) \nmid |G|$,
where $G$ denotes the group under consideration. In addition to the basic
definitions, we discuss Schur multipliers, twisted group algebras and
representation groups, and explain their role in the study of projective
representations. We then show how projective representations arise naturally
in the study of linear representations through Clifford theory. Throughout
the notes, we present numerous examples and applications that highlight the
interplay between projective and linear representation theory.
In the final part, we discuss several advanced topics that go beyond the
introductory material and may serve as a starting point for further study.
We also include a collection of open problems and possible directions for
future research.
These notes are intended for readers with a basic background in the
representation theory of finite groups. Familiarity with standard texts,
such as those by J.-P. Serre and B. Steinberg, will be helpful.
\end{abstract}


\vspace{.5cm}

\noindent

\maketitle

\tableofcontents 

\section{Introduction}
The theory of projective representations concerns homomorphisms from a group into projective linear groups. This subject was systematically developed by Schur in a celebrated series of papers \cite{Schur1904,Schur1907,Schur1911} and has since become an important branch of representation theory, with numerous applications in mathematics and physics. Unlike linear representations, projective representations are defined up to scalar factors and naturally arise in the study of central extensions, group cohomology, quantum mechanics, operator algebras, and harmonic analysis. In quantum mechanics, physical states are represented by rays in a Hilbert space rather than by individual vectors, since vectors differing by a scalar of modulus one represent the same physical state. Consequently, symmetry transformations of quantum systems naturally lead to projective representations \cite{Bargmann1954, Wigner1959}. Projective representations also play an important role in the study of quantum symmetries and their associated central extensions \cite{NeebOlafsson2017, Landsman2017}. Every linear representation of a group determines a projective representation; however, the converse does not necessarily hold. Thus, the study of projective representations involves additional structural and cohomological considerations beyond those encountered in linear representation theory.

The projective representations of finite abelian groups have been studied extensively. Morris \cite{Morris1973} initiated their systematic study, and his work was subsequently extended by Morris, Saeed-ul-Islam, and Thomas \cite{Morris1987}. Projective representations have also been explicitly described for several other important classes of finite groups, including dihedral groups \cite[Theorem 3.7.3]{Karpilovsky1}, symmetric groups \cite{Morris1962,Nazarov1988,Nazarov1990,Schur1911,Wales1979}, and Heisenberg groups \cite{PS,PSN}.

A central role in the theory of projective representations is played by the 
\emph{Schur multiplier} of a group $G$, defined as the second cohomology group
$H^{2}(G,\mathbb{C}^{\times}),$
where $\mathbb{C}^{\times}$ is regarded as a trivial $G$-module. The Schur 
multiplier encodes fundamental information about the projective representations 
of $G$ and their connections with central extensions and representation groups.
In this section, we introduce the basic definitions and properties of projective 
representations and the Schur multiplier. We also discuss the 
inflation--restriction exact sequence, which plays a key role in relating the 
cohomology groups of a group, its normal subgroups, and the corresponding 
quotient groups. For a detailed account of the Schur multiplier of finite 
groups, we refer the reader to \cite{Schur}.
By \cite[Corollary~2.2.11]{Schur}, the determination of the Schur multiplier 
of a finite nilpotent group reduces to that of finite $p$-groups. In conjunction 
with Theorem~\ref{proj_directproduct}, this shows that the study of projective 
representations of finite nilpotent groups likewise reduces to the corresponding 
problem for finite $p$-groups. 
Unless stated otherwise, all representations are considered over the field 
$\mathbb{F}=\mathbb{C}$. Whenever a different field is used, it will be 
specified explicitly. We also note that several of the results presented here 
remain valid over an arbitrary field~$\mathbb{F}$.

Recall that ordinary representations of a group $G$ over a field $\F$ can be viewed as modules over the group algebra $\F G$. In a similar spirit, projective
representations can be studied through modules over an appropriate twisted group algebra. With this motivation, in Section~\ref{Twisted Group Algebra}, we introduce the twisted group algebra $\F^\alpha G$ associated with a $2$-cocycle $\alpha$ and establish its connection with projective representations. In particular, we show that $\alpha$-representations of
$G$ are precisely the $\F^\alpha G$-modules. We also investigate the number
of irreducible $\alpha$-representations of $G$ and determine the number of irreducible $\alpha$-representations for each $2$-cocycle $\alpha$.
A fundamental approach to the study of complex projective representations of a finite group $G$ is through a \emph{representation group} $G^*$. This is a central extension of $G$ such that $G$ is a central quotient of $G^*$, and the linear representations of $G^*$ give rise to the projective representations of $G$. In Section~\ref{existence_repgroup}, we provide two different proofs of the existence of such a representation group $G^*$. We also explain explicitly how to construct projective representations of $G$ from linear representations of $G^*$ and illustrate the construction with several examples.

In Section \ref{Induced representations, Mackey's Results, and  Clifford Theory}, we study induced projective representations, their restrictions to subgroups, and the corresponding conjugate representations and inertia groups. We establish Mackey's results, Frobenius reciprocity, and the intertwining number theorem. We also discuss Clifford theory and the extension of invariant projective representations.
In Section~\ref{Applications of projective representations to Linear representations}, we discuss an application of projective representations to linear representation theory. We show how an irreducible representation of a normal subgroup with an invariant character gives rise to a projective representation of the whole group. We study the associated cocycle and the obstruction to extending the given representation linearly, and establish a Clifford correspondence.
In Section \ref{Further Discussions and Questions}, we discuss further topics, including the relationship between twisted and ordinary group algebras, projective representations of finite abelian and dihedral groups, Heisenberg groups and their t-variants, and direct products of groups. We also consider projective representations over fields other than C and introduce the twisted group ring isomorphism problem, along with related open questions.

\vspace{.5cm}

\noindent {\bf Acknowledgment:}
These notes grew out of lectures delivered by S. Hatui at the NCM Advanced Instructional School on Schur Multiplier and Representation Theory, HRI, Prayagraj (December 4–16, 2025), and by P. Singla at the NCM Advanced Instructional School on Representation Theory, CMI, Chennai (20 June – 09 July 2022). The authors are grateful to the organisers and participants of these schools for their questions, suggestions, and feedback. They also thank Sahanawaj Sabnam and Poonam Nayak (NISER Bhubaneswar) for carefully reading an earlier version of these notes and providing several helpful comments.


\bigskip

\noindent We start with the  definition of projective representation of a group $G$: 
\begin{definition}
Let $V$ be a vector space over a field $\F$. A map $\rho\colon G \to \GL(V)$ is called a \emph{projective representation} of $G$ over $\F$ if there exists a mapping $\alpha\colon G \times G \to \F^{\times}$ such that:
\begin{align*}
&\rho(x)\rho(y) = \alpha(x, y)\rho(xy) \quad \forall x, y \in G,\\
\,\text{and }\,&\rho(1) = \operatorname{Id}_V.
\end{align*}
We say $\rho$ is an \emph{$\alpha$-representation} (or $\alpha$-rep) of $G$. The dimension of an $\alpha$-rep is $\dim(V)$.
\end{definition}
Observe that if $\rho:G \to GL(V)$ is a projective representation, then it induces a group homomorphism
\[
\overline{\rho}:G \longrightarrow PGL(V),
\]
where $\overline{\rho}(g)$ is the image of $\rho(g)$ in $PGL(V)=GL(V)/\mathbb{F}^\times$.
Conversely, given a group homomorphism
\[
\overline{\rho}:G \longrightarrow PGL(V),
\]
one may choose, for each $g\in G$, a representative $\rho(g)\in GL(V)$ of the coset $\overline{\rho}(g)$. Such a choice determines a projective representation of $G$.
Thus, projective representations of $G$ are precisely homomorphisms from $G$ into $PGL(V)$, up to the choice of representatives in $GL(V)$.

\begin{example}
 Every linear representation is a projective representation with $\alpha = 1$.
    \end{example}

    \begin{example}[a projective representation of $\mathbb{Z}/2\mathbb{Z} \times \mathbb{Z}/2\mathbb{Z}$] \label{example1}
Let 
\[
G = \mathbb{Z}/2\mathbb{Z} \times \mathbb{Z}/2\mathbb{Z}.
\]
Define a map $\rho: G \to GL_2(\mathbb{C})$ by
\[
\rho(1,0) = \begin{pmatrix} 1 & 0 \\ 0 & -1 \end{pmatrix}, \quad
\rho(0,1) = \begin{pmatrix} 0 & 1 \\ 1 & 0 \end{pmatrix}, \quad
\rho(1,1) = \begin{pmatrix} 0 & -1 \\ 1 & 0 \end{pmatrix}.
\]
Observe that
\[
\rho(1,0)\rho(0,1) = - \rho(1,1), \qquad
\rho(0,1)\rho(1,0) = \rho(1,1),
\]
Hence, $\rho$ is an $\alpha$-representation of $G$, where the corresponding  $\alpha$ satisfies
\[
\alpha((m,n),(m',n')) = (-1)^{m n'}, \quad m,n,m',n' \in \{0,1\}.
\]
\end{example}

 Using the associativity of linear operators: $$(\rho(x)\rho(y))\rho(z) = \rho(x)(\rho(y)\rho(z)) \forall x,y,z \in G, $$ we get 
$(\alpha(x, y)\rho(xy))\rho(z) = \rho(x)(\alpha(y, z)\rho(yz))$,
which implies
$$\alpha(x, y)\alpha(xy, z)\rho(xyz) = \alpha(y, z)\alpha(x, yz)\rho(xyz) .$$
Since $\rho(g)$ is invertible (in $\GL(V)$), we can cancel $\rho(xyz)$ to get the following 2-cocycle Identity:
\begin{align*}
\alpha(x, y)\alpha(xy, z) = \alpha(y, z)\alpha(x, yz) \quad \forall x, y, z \in G
\end{align*}
Additionally, from $\rho(1) = \operatorname{Id}_V$:
$ \rho(x) = \rho(x)\rho(1) = \alpha(x, 1)\rho(x)$, which implies $\alpha(x, 1) = 1 $.
Similarly, $\alpha(1, x) = 1$.
So, $\alpha(x, 1) = \alpha(1, x)=\alpha(1,1) = 1$.

This motivates the following definition.

\begin{definition}
A map $\alpha\colon G \times G \to F^{\times}$ satisfying the condition 
$$\alpha(x, y)\alpha(xy, z) = \alpha(y, z)\alpha(x, yz) \quad \forall x, y, z \in G$$ 
and   $\alpha(x, 1) = \alpha(1, x) = 1$ is called a 2-cocycle of $G$.
The set of all such cocycles is denoted by
$ Z^2(G, \F^{\times}) $.
\end{definition}
The 2-cocycles are classically called factor sets or multipliers. 
\begin{definition} Let $\rho_1: G \to \GL(V_1)$ and $\rho_2: G \to \GL(V_2)$ be two $\alpha_i$-reps, where $\alpha_i \in Z^2(G, \F^{\times})$.  Then, $\rho_1$ is \emph{projectively equivalent} to $\rho_2$ if there exists a vector space isomorphism $f: V_1 \to V_2$ and a map $\mu: G \to F^{\times}$ (with $\mu(1)=1$) such that:
\begin{align*}
\rho_2(g) = \mu(g) f \rho_1(g) f^{-1} \quad \forall g \in G
\end{align*}
If $\mu = 1$, we say $\rho_1$ is \emph{linearly equivalent} to $\rho_2$.
\end{definition}

    \begin{example}[Projectively equivalent]
Let $G=C_2=\langle g \mid g^2=1\rangle$.
Consider the one-dimensional representations
    \[
    \rho_1(g)=1,\qquad \rho_2(g)=-1.
    \]
    Define $\mu:G\to \mathbb{C}^\times$ by
$   
    \mu(1)=1,\qquad \mu(g)=-1.
$   
    Then
    \[
    \rho_2(g)=\mu(g)\rho_1(g),
    \]
    so $\rho_1$ and $\rho_2$ are projectively equivalent. But, they are not linearly equivalent.
\end{example}

Projectively equivalent representations need not have identical cocycles. Instead, their cocycles differ by a $2$-coboundary. Hence, the natural object to study is the quotient of the group of $2$-cocycles by the group of $2$-coboundaries, namely
the second cohomology group
$H^2(G,\mathbb F^\times)$,
which is called the \emph{Schur multiplier} when $F=\mathbb{C}$.
If an $\alpha_1$-representation of $G$ is projectively equivalent to an $\alpha_2$-representation of $G$, then it is easy to check that $\alpha_2(x,y)=\mu(x)\mu(y)\mu(xy)^{-1}\alpha_1(x,y)$ for a map $\mu:G \to \mathbb F^\times$. To relate these kinds of projectively equivalent representations, we therefore introduce the second cohomology group of $G$ having coefficients in $\F$, and investigate its fundamental properties.


\begin{definition}
A map $\alpha: G \times G \to \F^{\times}$ is called a \emph{2-coboundary} of $G$ if there exists a map $\mu: G \to \F^{\times}$ (with $\mu(1)=1$) such that:
\begin{align*}
\alpha(x, y) = \mu(x)\mu(y)\mu(xy)^{-1} \quad \forall x, y \in G
\end{align*}
Let $B^2(G, \F^{\times})$ be the set of all 2-coboundaries of $G$. Note that $B^2(G, \F^{\times}) \subseteq Z^2(G, \F^{\times})$. We define the \emph{Second Cohomology Group} over $\F$:
\[ H^2(G, \F^{\times}) = \frac{Z^2(G, \F^{\times})}{B^2(G, \F^{\times})} \]
\end{definition}
The group $H^2(G, \mathbb{C}^{\times})$ is called  the Schur Multiplier of $G$. For $\alpha \in Z^2(G, \F^{\times})$, $[\alpha]$ denotes its class in $H^2(G, \F^{\times})$. 
\begin{lemma}\label{cohomologous}
Let $\rho_i: G \to \GL(V_i)$ ($i=1, 2$) be two $\alpha_i$-reps of $G$, with $\alpha_i \in Z^2(G, \F^{\times})$.
If $\rho_1$ is projectively equivalent to $\rho_2$, then $[\alpha_1] = [\alpha_2]$ in $H^2(G, \F^{\times})$.
\end{lemma}
\begin{proof}
There is a vector space isomorphism $f: V_1 \to V_2$ such that $\rho_2(g) = \mu(g) f \rho_1(g) f^{-1}$ for some $\mu: G \to \F^{\times}$.
Compute the product $\rho_2(g)\rho_2(h)$:
\[ \rho_2(g)\rho_2(h) = \alpha_2(g, h)\rho_2(gh) \]
Substitute the equivalence relation:
\begin{align*}
  \alpha_2(g, h)\rho_2(gh)=   \mu(g) f \rho_1(g) f^{-1} \cdot \mu(h) f \rho_1(h) f^{-1} &= \mu(g)\mu(h) f \rho_1(g)\rho_1(h) f^{-1} \\
 &= \mu(g)\mu(h) f (\alpha_1(g, h)\rho_1(gh)) f^{-1}\\ 
 &= \mu(g)\mu(h)\alpha_1(g, h) f \rho_1(gh) f^{-1} 
\end{align*}
On the other hand:
 $\alpha_2(g, h)\rho_2(gh) = \alpha_2(g, h) \mu(gh) f \rho_1(gh) f^{-1} $.
Upon comparing the coefficients:
\[ \alpha_2(g, h)\mu(gh) = \mu(g)\mu(h)\alpha_1(g, h) \]
\[ \alpha_2(g, h) = \mu(g)\mu(h)\mu(gh)^{-1} \alpha_1(g, h). \]
This implies $[\alpha_1] = [\alpha_2]$.
\end{proof}
\begin{lemma}\label{projequiv}
Let $\alpha_1,\alpha_2 \in Z^2(G,\F^\times)$ be two $2$-cocycles such that
$[\alpha_1] = [\alpha_2] \in H^2(G,\F^\times).$
Then there exists a dimension-preserving  bijection between the set of
$\{\alpha_1$-representations of $G\}\longleftrightarrow\{\alpha_2$-representations of $G\}$.
\end{lemma}
\begin{proof}
Since $[\alpha_1]=[\alpha_2]$, there exists a map
$f : G \to \F^\times$ such that
\[
\alpha_2(x,y)
=
\alpha_1(x,y)\,
f(x)f(y)f(xy)^{-1}
\qquad \text{ for all } x,y \in G.
\]
Let $\rho : G \to \GL(V)$ be an $\alpha_1$-representation of $G$, so that
\[
\rho(x)\rho(y) = \alpha_1(x,y)\rho(xy).
\]
Define a new map $\rho' : G \to \GL(V)$ by
\[
\rho'(g) := f(g)\rho(g), \qquad g \in G.
\]
Then for all $x,y \in G$,
\begin{align*}
\rho'(x)\rho'(y)
&= f(x)f(y)\rho(x)\rho(y) 
= f(x)f(y)\alpha_1(x,y)\rho(xy) = \alpha_2(x,y) f(xy)\rho(xy) = \alpha_2(x,y)\rho'(xy).
\end{align*}
Hence $\rho'$ is an $\alpha_2$-representation of $G$.
This construction is reversible, and it clearly preserves the
underlying vector space. Therefore it induces a dimension-preserving
bijection between the sets of $\alpha_1$- and $\alpha_2$-representations
of $G$.
\end{proof}
We remark that above bijection also preserves irreducibility, equivalence classes as well as sum of representations. 
\begin{remark}
 \label{cyclic-trivial-schur}
  Let $G=\langle g \rangle$ be a finite cyclic group of order $n$.  Then every projective representation  of $G$ over $\C$ is projectively equivalent to a linear representation. It follows that, $H^2(G,\mathbb{C}^\times)=1$.
\end{remark}
\begin{proof}
    Let
$\rho : G \to \operatorname{GL}(V)$
be an $\alpha$-representation of $G$, where
$\alpha \in Z^2(G,\mathbb{C}^\times).$
Then we have
\[
\rho(x)\rho(y)=\alpha(x,y)\rho(xy)
\qquad \text{for all } x,y\in G.
\]
Now we compute $\rho(g)^n$ step by step.
First,
$$\rho(g)^2
=
\rho(g)\rho(g)
=
\alpha(g,g)\rho(g^2).$$
$$\rho(g)^3
=
\rho(g)^2\rho(g) 
=
\alpha(g,g)\rho(g^2)\rho(g) 
=
\alpha(g,g)\alpha(g^2,g)\rho(g^3).$$
Continuing inductively, we obtain
$$\rho(g)^n
=
\alpha(g,g)\alpha(g^2,g)\cdots\alpha(g^{n-1},g)\rho(g^n).$$
Hence
$
\rho(g)^n
=
\mu(g)I,
\text{ where }
\mu(g)
=
\alpha(g,g)\alpha(g^2,g)\cdots\alpha(g^{n-1},g).$
Choose $\lambda(g)\in \mathbb{C}^\times$ such that
$
\lambda(g)^n=\mu(g)^{-1}.
$
Define
$\rho'(g^i)=\lambda(g)^i\rho(g)^i, \forall i.$
Then
$$
(\rho'(g))^n
=
\lambda(g)^n\rho(g)^n
=
\mu(g)^{-1}\mu(g)I
=
I = \rho'(g^n).
$$
Therefore $\rho'$ is a linear representation of $G$.
Moreover, $\rho'$ is projectively equivalent to $\rho$
and $\alpha(x,y)=(\lambda(x) \lambda(y)\lambda(xy)^{-1})^{-1} \in B^2(G,\mathbb C^\times$).
Therefore, \[
H^2(G,\mathbb{C}^\times)=1.
\]
\end{proof}
Now onward, we will focus on determining the projective representations of $G$ over $\mathbb C$. The results that are true over the general field $\mathbb F$ are stated so. However, our focus and example are to determine the complex projective representations. As a first step,  it is essential to determine the Schur multiplier of $G$. However, computing the Schur multiplier of a group directly is, in general, a difficult problem. In fact, even the following fundamental question remains open.

\begin{question}
Classify all groups with trivial Schur multiplier.
\end{question}

 We next recall a well-known description of the Schur multiplier of the direct product of two groups, which follows from \cite[Theorem 3.13, Chapter 2]{Karpilovsky1}. We denote the commutator subgroup of a group $G$ by $G'$.
\begin{theorem}\label{directproduct}
If $G = H \times K$, then 
$$
\mathrm{H}^2(G, \mathbb{C}^{\times}) \cong\mathrm{H}^2(H, \mathbb{C}^{\times}) \times \mathrm{H}^2(K, \mathbb{C}^{\times}) \times \mathrm{Hom}(H/H' \otimes_{\mathbb Z} K/K', \mathbb{C}^{\times}),$$ 
where the isomorphism $\phi: \mathrm{H}^2(H, \mathbb{C}^{\times}) \times \mathrm{H}^2(K, \mathbb{C}^{\times}) \times \mathrm{Hom}(H/H' \otimes_{\mathbb Z} K/K', \mathbb{C}^{\times}) \to \mathrm{H}^2(H \times K, \mathbb{C}^{\times})$ is given 
by the map
\[
([\beta],[\gamma],f) \longmapsto [\alpha], 
\]
such that $\alpha(h_1k_1,h_2k_2)=\beta(h_1,h_2)\,\gamma(k_1,k_2)\,f(\overline{h_1}\otimes\overline{k_2}), $ for $ h_1,h_2 \in H, $  $k_1,k_2 \in K, \overline{h_1}=h_1H', \overline{k_2}=k_2K'$.
\end{theorem}
By the above isomorphism and Remark~\autoref{cyclic-trivial-schur}, we get the following result. 

 \begin{theorem}[Corollary 2.2.12, \cite{Schur}]
Let \(G\) be a finite abelian \(p\)-group, say
\[
G = \mathbb{Z}/p^{n_1}\mathbb{Z} \times \cdots \times \mathbb{Z}/p^{n_m}\mathbb{Z},
\quad m \ge 2 \text{ and } n_1 \geq n_2 \geq \cdots \geq n_m >0.
\]
Then \[
H^2(G,\mathbb{C}^\times) \cong \prod_{k=2}^{m}  (\mathbb{Z}/p^{n_k}\mathbb{Z})^{k-1}.
\]
\end{theorem}
Any finite abelian group is a direct product of abelian $p$-groups, therefore, it is easy to determine their Schur multiplier.
\medskip 

\noindent
A standard approach to computing the Schur multiplier of a group is to relate it to the Schur multipliers of its subgroups and quotient groups via suitable homomorphisms. We now introduce these homomorphisms and establish their basic properties. These maps provide powerful tools for determining the Schur multiplier of $G$ in many cases.
\subsection{Restriction, Inflation, and Transgression Maps}  
Let
\[
1 \longrightarrow N \longrightarrow G \longrightarrow G/N \longrightarrow 1
\]
be a short exact sequence of groups. Suppose $A$ is an abelian group.

\subsubsection{Restriction Homomorphism}
The \emph{restriction map}
$\Res : H^{2}(G,A) \longrightarrow H^{2}(N,A)$
is defined as follows.
If $\alpha \in Z^{2}(G,A)$, then
\[
(\Res (\alpha))(n_1,n_2)
=
\alpha(n_1,n_2),
\qquad n_1,n_2 \in N.
\]
This induces a well-defined group homomorphism on cohomology.

\subsubsection{Inflation Homomorphism}

The \emph{inflation map}
$\Inf : H^{2}(G/N,A) \longrightarrow H^{2}(G,A)$
is defined by lifting cocycles from $G/N$ to $G$.
For $\beta \in Z^{2}(G/N,A)$, define
\[
(\Inf (\beta))(g_1,g_2)
=
\beta(g_1N,g_2N),
\qquad g_1,g_2 \in G.
\]
Then $\Inf(\beta) \in Z^{2}(G,A)$, and its cohomology class $[\Inf(\beta)]$ depends only
on $[\beta]$.

\subsubsection{Transgression Homomorphism}

Assume that $N$ is central in $G$.
The \emph{transgression map}
$\Tra : \Hom(N,A) \longrightarrow H^{2}(G/N,A)$
is defined as follows.
Choose a section
$\mu : G/N \longrightarrow G$
of the natural projection.
For $\chi \in \Hom(N,A)$, define a $2$-cocycle
$\alpha_\chi \in Z^{2}(G/N,A)$ by
\[
\alpha_\chi(x,y)
=
\chi\!\left(\mu(x)\mu(y)\mu(xy)^{-1}\right),
\qquad x,y \in G/N.
\]
The cohomology class $[\alpha_\chi]$ is independent of the choice of section,
and we define
$\Tra(\chi) = [\alpha_\chi].$

\subsubsection{Exact Sequence}
(Hochschild Serre Exact sequence)
Let
\[
1 \longrightarrow N \longrightarrow G \longrightarrow G/N \longrightarrow 1
\]
be a central extension of groups. Then the following induced sequence is exact (see \cite[Theorem 1.5.1]{Schur}).
\[
\Hom(G,A)
\;\xrightarrow{\Res}\;
\Hom(N,A)
\;\xrightarrow{\Tra}\;
H^{2}(G/N,A)
\;\xrightarrow{\Inf}\;
H^{2}(G,A),
\]
which is fundamental in the study of twisted group algebras and projective
representations.


\subsection{Indecomposable and Irreducible $\alpha$-representations}
Let $\rho_1: G \to \GL(V_1)$ and $\rho_2: G \to \GL(V_2)$ be $\alpha$-representations. Define $\rho_1 \oplus \rho_2: G \to \GL(V_1 \oplus V_2)$ by: 
\[ (\rho_1 \oplus \rho_2)(g)(v_1 + v_2) = \rho_1(g)(v_1) + \rho_2(g)(v_2). \]
Check that $\rho_1 \oplus \rho_2$ is an $\alpha$-representation.

\begin{definition}Let $G$ be a group and  $\alpha \in Z^2(G,\mathbb{F}^\times)$.
Let $\rho : G \to \GL(V)$ be an $\alpha$-representation of $G$.

(1) A subspace $W \subseteq V$ is called \emph{$G$-invariant} if
\[
\rho(g)w \in W \qquad \text{for all } g \in G,\; w \in W.
\]
In this case, we also say that $W$ is a \emph{subrepresentation} of $V$.

(2)
The representation $\rho$ is said to be \emph{indecomposable} if $V$ cannot be written as a direct sum of two non-zero $G$-invariant subspaces.

(3) The representation $\rho$ is said to be \emph{irreducible} if $V$ has no proper nonzero $G$-invariant subspaces.

(4) $\rho$ 
is called \emph{completely reducible} if $V$ can be written as a direct sum of irreducible $G$-invariant subspaces. That is, there exist irreducible $\alpha$-subrepresentations $V_1,\dots,V_k \subseteq V$ such that
\[
V = V_1 \oplus \cdots \oplus V_k,
\]
where each $V_i$ is $G$-invariant.
\end{definition}
Note that, when $\mathbb{F}=\mathbb{C}$, irreducible and indecomposable representations coincide for finite groups \(G\).
\begin{example}
    Check that  the map $\rho$ defined in Example \ref{example1} is an irreducible $\alpha$-representation of $\mathbb{Z}/2\mathbb{Z} \times \mathbb{Z}/2\mathbb{Z}$.
\end{example}

\begin{definition}
Let $\rho : G \to \mathrm{GL}(V)$ and $\rho' : G \to \mathrm{GL}(W)$ be two $\alpha$-representations of a group $G$. A linear map
$T : V \to W$
is called a $G$-linear (or intertwining) map between $V$ and $W$ if
\[
T\,\rho(g) = \rho'(g)\,T \quad \text{for all } g \in G.
\]
Equivalently, the following diagram commutes for every $g \in G$:
\[
\begin{array}{ccc}
V & \xrightarrow{\ \rho(g)\ } & V \\
\downarrow T & & \downarrow T \\
W & \xrightarrow{\ \rho'(g)\ } & W
\end{array}
\]
Set of all $G$-linear maps between $V$ and $W$ will be denoted by
Hom$_G(V,W)$ which is a subspace of Hom$(V,W)$.
\end{definition}

As a generalization of Maschke's theorem in linear representation theory, we next prove the following result (see \cite[Chapter 3, Theorem 2.10]{Karpilovsky1}).

\begin{theorem}[Maschke]Let $G$ be a finite group and  $\alpha \in Z^2(G,\mathbb{F}^\times)$.
Let $\rho : G \to \GL(V)$ be an $\alpha$-representation of $G$.
Suppose that the characteristic of the field $\F$ does not divide the
order of $G$. Then $V$ is completely
reducible.
\end{theorem}

\begin{proof}
Let $W$ be an subrepresentation of $V$. Since $V$ is a vector
space over $\F$, there exists a complementary subspace $W'$ such that
\[
V = W \oplus W'.
\]
Let $\theta : V \to W$ be the projection map onto $W$ with kernel $W'$. We denote the map $\rho(x)$ by $u_x$ for $x\in G$.
Define a map $\varphi : V \to V$ by
\[
\varphi(v) = \frac{1}{|G|} \sum_{x \in G} u_x \, \theta(u_x^{-1}v),
\qquad v \in V,
\]
which is well-defined since $|G| \neq 0$ in $\F$. Observe that $\varphi$ is a linear map.
We claim that $\varphi \in \mathrm{Hom}_G(V,V)$. Indeed, for
any $y \in G$ and $v \in V$,
\[
\begin{aligned}
\varphi \rho(y) (v)=\varphi(u_y v)
&= \frac{1}{|G|} \sum_{x \in G} u_x \, \theta(u_x^{-1} u_y v)
 = \frac{1}{|G|} \sum_{z \in G} u_{y z} \, \theta(u_{y z}^{-1} u_y v) \\
&=  \left( \frac{1}{|G|} \sum_{z \in G} u_yu_z \, \theta(u_z^{-1} v) \right)=u_y\left( \frac{1}{|G|} \sum_{z \in G} u_z \, \theta(u_z^{-1} v) \right)
= \rho(y)\varphi(v),
\end{aligned}
\]
where we have made the change of variables $z = y^{-1}x$.
Now suppose that $v \in W$. We also have $\theta(u_x^{-1}v)=u_x^{-1}v$ for all $x \in G$. Hence
\[
\varphi(v)
= \frac{1}{|G|} \sum_{x \in G} u_x (u_x^{-1} v)
= v.
\]
Thus $\varphi$ acts as the identity on $W$.
Set
$W'' = \ker \varphi.$
It is easy to check that $W''$ is a
subrepresentation of $V$, and clearly $W \cap W'' = \{0\}$.
Finally, for any $v \in V$,
$v = \varphi(v) + (v - \varphi(v)),$
where $\varphi(v) \in W$ and $v - \varphi(v) \in W''$. Hence
$V = W \oplus W'',$
showing that $W$ has an complement $W''$ which is a subrepresentation of $V$.
Therefore, $V$ is completely reducible.

\end{proof}

\begin{theorem}[Schur's Lemma for Projective Representations]
Let $\alpha \in Z^{2}(G,\C^\times)$.
\begin{enumerate}
\item[(i)]
If $\rho_i: G \to GL(V_i)$, $i=1,2$ are two irreducible $\alpha$-representations of $G$ and
$\phi \in \mathrm{Hom}_G(V_1,V_2)$, then
either $\phi = 0$ or $\phi$ is an isomorphism.

\item[(ii)]
If $\rho: G \to GL(V)$ is an irreducible $\alpha$-representation of $G$ and
$\phi \in \mathrm{Hom}_G(V,V)$, then
\[
\phi = \lambda I_V
\qquad \text{for some } \lambda \in \C.
\]
\end{enumerate}
\end{theorem}

\begin{proof}
\textbf{(i)}
Let $\phi \in \mathrm{Hom}_G(V_1,V_2)$.
Then
\[
(\phi\rho_1(g)) (v) = (\rho_2(g) \phi)  (v)
\qquad \text{ for all } g \in G,\ v \in V_1.
\]
Then it is easy to check that, $\ker \phi$ is a $G$-invariant subspace of $V_1$.
Since $\rho_1$ is irreducible, we have either
$\ker \phi = 0 \quad \text{or} \quad \ker \phi = V_1.$
If $\ker \phi = V_1$, then $\phi = 0$.
Otherwise, $\phi$ is injective.
Since, the image $\operatorname{Im} \phi$ is a $G$-invariant subspace of $V_2$ and
$\rho_2$ is irreducible, we must have
$\operatorname{Im} \phi = V_2.$
Thus $\phi$ is an isomorphism.

\medskip

\textbf{(ii)} If $\phi \neq 0$, then
by part~(i),  $\phi$ is an isomorphism on $V$.
Let $\lambda \in \C$ be an eigenvalue of $\phi$ (which exists
since $\C$ is algebraically closed), and consider the operator
$\psi := \phi - \lambda I_V : V \to V.$
Then it is easy to check that 
$\psi \in \mathrm{Hom}_G(V,V)$.
Since $\lambda$ is an eigenvalue, $\psi$ is not an isomorphism.
Hence, by part~(i), it follows that $\psi = 0$.
Therefore,
$\phi = \lambda I_V.$

\end{proof}

The group algebra plays a fundamental role in the study of linear representations of a finite group. Analogously, in the theory of projective representations, the corresponding algebraic object is the twisted group algebra. We introduce the twisted group algebra in the next section and establish some of its basic properties which can be found in \cite[Chapter 3, Section 2]{Karpilovsky1}.

\section{Twisted Group Algebra}\label{Twisted Group Algebra}

Let $G$ be a group and $\mathbb F$ a field.  Let $\alpha \in Z^2(G, \F^{\times})$. Define $\F^{\alpha}G$ as a vector space over $\F$ with basis $X = \{ u_g : g \in G \}$. Define multiplication in $\F^{\alpha}G$ distributively using:
\begin{align*}
u_x u_y = \alpha(x, y) u_{xy} \quad \text{ for all } x, y \in G.
\end{align*}
\begin{lemma}For a finite group $G$, 
$\F^\alpha G$ is a finite-dimensional $\F$-algebra with identity $u_1$.
 Each $u_x$ is a unit, with inverse
    \[
    u_x^{-1} = \alpha(x,x^{-1})^{-1} u_{x^{-1}} = \alpha(x^{-1},x)^{-1} u_{x^{-1}}.
    \]
\end{lemma}

\begin{proof}
\textbf{Step 1: Associativity.} \\
For any $x,y,z \in G$, we have
\[
(u_x \cdot u_y) \cdot u_z = (\alpha(x,y) u_{xy}) \cdot u_z = \alpha(x,y) \alpha(xy,z) u_{xyz},
\]
\[
u_x \cdot (u_y \cdot u_z) = u_x \cdot (\alpha(y,z) u_{yz}) = \alpha(y,z) \alpha(x,yz) u_{xyz}.
\]
By the cocycle condition,
\[
\alpha(x,y) \alpha(xy,z) = \alpha(y,z) \alpha(x,yz),
\]
so $(u_x \cdot u_y) \cdot u_z = u_x \cdot (u_y \cdot u_z)$. This proves associativity.

\textbf{Step 2: Identity.} \\
Check that $u_1$ is the identity:
\[
u_1 \cdot u_x = \alpha(1,x) u_{1x} = u_x, \qquad
u_x \cdot u_1 = \alpha(x,1) u_{x1} = u_x.
\]
Hence $u_1$ is indeed the identity element of $\F^\alpha G$.

\textbf{Step 3: Inverses.} \\
For $x \in G$, define
$l := \alpha(x,x^{-1})^{-1} u_{x^{-1}}.$
Then
\[
u_x \cdot l = \alpha(x,x^{-1}) u_{xx^{-1}} \cdot \alpha(x,x^{-1})^{-1} = u_1,\text{ and }
l \cdot u_x = \alpha(x^{-1},x) u_{x^{-1}x} \cdot \alpha(x^{-1},x)^{-1} = u_1.
\]
Thus, every $u_x$ is a unit in $F^\alpha G$.

\textbf{Step 4: Finite-dimensionality.} \\
If $G$ is finite, then $\dim_\F \F^\alpha G = |G|$.

\end{proof}
 
The finite-dimensional $\F$-algebra $\F^\alpha G$ is called the \emph{twisted
group algebra} of $G$ over $\F$. Note that if $\alpha(x,y) = 1$ for all $x,y \in G$, 
then 
\[
\F^\alpha G \cong \F G,
\]
the usual group algebra of $G$ over $\F$.

\begin{definition} Let $\alpha, \beta \in Z^2(G, \F^{\times})$ and $\F^{\alpha}G$ and $\F^{\beta}G$ be the twisted group algebras of $G$. Let $\{u_g\}$ and $\{v_g\}$ be the bases for $\F^{\alpha}G$ and $\F^{\beta}G$ respectively.
We say  $\F^{\alpha}G$ and $\F^{\beta}G$ are equivalent if there is an $\F$-algebra isomorphism $\psi: \F^{\alpha}G \to \F^{\beta}G$ and a map $t: G \to \F^{\times}$ such that:
 $\psi(u_g) = t(g) v_g$ for all $g \in G$.
\end{definition}

\begin{lemma}
The twisted group algebras $\F^{\alpha}G$ and $\F^{\beta}G$ are equivalent as
$\F$-algebras if and only if $[\alpha]=[\beta]$ in $H^2(G,\F^{\times})$.
Moreover:
\begin{enumerate}
\item If $\alpha$ is a $2$-coboundary, then $\F^{\alpha}G \cong \F G$.
\item There is a bijective correspondence between the  cohomology group $H^2(G,\F^{\times})$ and the equivalence
classes of twisted group algebras of $G$ over $\F$ via the map $$[\alpha] \longmapsto \F^\alpha G.$$
\end{enumerate}
\end{lemma}

\begin{proof}
Let $\alpha,\beta \in Z^2(G,\F^{\times})$ and denote by
$\{u_g \mid g\in G\}$ and $\{v_g \mid g\in G\}$ the standard bases of
$\F^{\alpha}G$ and $\F^{\beta}G$, respectively. Thus,
\[
u_x u_y = \alpha(x,y)u_{xy},
\qquad
v_x v_y = \beta(x,y)v_{xy}
\quad
(x,y\in G).
\]

\medskip
\noindent
\textbf{($\Rightarrow$)}
Suppose $\F^{\alpha}G \cong \F^{\beta}G$ as $\F$-algebras
such that $\Phi:\F^{\alpha}G \to \F^{\beta}G$ be an $\F$-algebra isomorphism with
$\Phi(u_g)=\lambda(g)v_g
 \text{for some } \lambda(g)\in \F^{\times}.$
Using multiplicativity of $\Phi$, we obtain
$\Phi(u_x u_y)
=
\Phi(u_x)\Phi(u_y).$
Hence
$\alpha(x,y)\lambda(xy)v_{xy}
=
\lambda(x)\lambda(y)\beta(x,y)v_{xy},$
which implies
\[
\alpha(x,y)
=
\lambda(x)\lambda(y)\lambda(xy)^{-1}\,\beta(x,y).
\]
Thus 
$[\alpha]=[\beta]$ in $H^2(G,\F^{\times})$.

\medskip
\noindent
\textbf{($\Leftarrow$)}
Conversely, suppose $[\alpha]=[\beta]$. Then there exists a map
$\lambda:G\to \F^{\times}$ such that
\[
\alpha(x,y)
=
\lambda(x)\lambda(y)\lambda(xy)^{-1}\beta(x,y)
\quad (x,y\in G).
\]
Define an $\F$-linear map $\Phi:\F^{\alpha}G\to\F^{\beta}G$ by
\[
\Phi(u_g)=\lambda(g)v_g.
\]
A direct computation shows that $\Phi$ preserves multiplication:
\[
\Phi(u_x u_y)
=
\alpha(x,y)\lambda(xy)v_{xy}
=
\lambda(x)\lambda(y)\beta(x,y)v_{xy}
=
\Phi(u_x)\Phi(u_y).
\]
Thus $\Phi$ is an $\F$-algebra isomorphism.

\medskip
\noindent
\textbf{(1)}
If $\alpha$ is a $2$-coboundary, then $[\alpha]=[1]$, where $1$ denotes
the trivial cocycle. Hence $\F^{\alpha}G \cong \F^1 G = \F G$.

\medskip
\noindent
\textbf{(2)}
By the first part, twisted group algebras $\F^{\alpha}G$ and
$\F^{\beta}G$ are equivalent if and only if $[\alpha]=[\beta]$.
Therefore, the result follows.

\end{proof}
\subsection{$\alpha$-representations are $\F^\alpha G$-modules}
Let $\rho : G \to \GL(V)$ be an $\alpha$-representation of $G$.
Define a map
\[
\widehat{\rho} : F^{\alpha}G \longrightarrow \End_F(V)
\]
by
\[
\widehat{\rho}\!\left(\sum_{g \in G} c_g u_g\right)
=
\sum_{g \in G} c_g \rho(g),
\qquad c_g \in F.
\]

We check that $\widehat{\rho}$ is an $\F$-algebra homomorphism. Indeed,
for basis elements $u_x,u_y \in F^{\alpha}G$,
\[
\widehat{\rho}(u_x u_y)
=
\widehat{\rho}\!\left(\alpha(x,y)u_{xy}\right)
=
\alpha(x,y)\rho(xy)
=
\rho(x)\rho(y)
=
\widehat{\rho}(u_x)\widehat{\rho}(u_y),
\]
and linearity completes the verification. Hence $V$ is naturally an
$F^{\alpha}G$-module.

Conversely, if $V$ is an $F^{\alpha}G$-module, then restricting the action
to the basis elements $\{u_g \mid g \in G\}$ defines a projective
representation
\[
\rho(g) := u_g \in GL(V),
\]
satisfying
\[
\rho(x)\rho(y) = \alpha(x,y)\rho(xy).
\]
Thus $\alpha$-representations of $G$ are in bijection with
$\F^{\alpha}G$-modules. Hence, we have the following result \cite[Chapter 3,  Theorem 2.5]{Karpilovsky1}.

\begin{theorem}
Let $\alpha \in Z^2(G, \F^{\times})$. Then, there is a one-to-one correspondence between the following sets
\[ \{ \alpha\text{-representations of } G \} \longleftrightarrow \{ \F^{\alpha}G\text{-modules} \} \]
This correspondence maps irreducible reps to simple modules, linear equivalence to isomorphism, sum to sum and completely reducible to semisimple.
\end{theorem}



Now we define an $\alpha$-regular representation here.
\begin{definition}[\(\alpha\)-regular representation]
For $\alpha \in Z^2(G,\mathbb C^\times)$,
the \emph{\(\alpha\)-regular representation} of \(G\) is the map \(\rho : G \to \mathrm{GL}(\mathbb{C}^\alpha G)\)  given by
\[
\rho(g)(u_h) = \alpha(g,h)\, u_{gh}, 
\quad \forall g,h \in G.
\]
It is easy to verify that $\rho$ is an $\alpha$-representation of $G$.
\end{definition}
\begin{definition}
    A module over a  ring is said to be semisimple if it is the direct sum of simple  submodules.
\end{definition} 
As a corollary of Maschke's theorem  by considering the regular $\alpha$-representation of $G$, we have the following
\begin{corollary}
$\C^\alpha G$ is a semisimple $\mathbb C$-algebra.   
\end{corollary}

\begin{theorem}
Every irreducible $\alpha$-representation of a finite group $G$
appears in the decomposition of the $\alpha$-regular representation. (i.e., every simple $\C^\alpha G$-module appears in the decomposition of regular $\C^\alpha G$-module)
\end{theorem}

\begin{proof}
Let $\alpha \in Z^{2}(G,\C^{\times})$ and let $A=\C^{\alpha}G$ be the
corresponding twisted group algebra and  $\{u_g \mid g \in G\}$ denotes a basis of
$\C^{\alpha}G$. Since $\C$ has characteristic
$0$, the algebra $A$ is semisimple.
Let $V$ be an irreducible $\alpha$--representation of $G$. Equivalently,
$V$ is an irreducible left $A$--module.
Choose a nonzero vector $v \in V$ and define a map
\[
\theta : A \longrightarrow V
\quad \text{by} \quad
\theta(u_x) = u_x \cdot v, ~ x\in G.
\]
Extend the map $\theta$  $\C$--linearly. For all $x,y \in A$, we have
\[
\theta(u_x u_y) = \alpha(x,y) \theta(u_{xy})= \alpha(x,y) u_{xy}\cdot v = u_x \cdot (u_y \cdot v) = u_x \cdot \theta(u_y),
\]
so $\theta$ is a homomorphism of left $A$--modules.
Since $v \neq 0, v \in \operatorname{Im}(\theta)$ and $V$ is irreducible, we have
$\operatorname{Im}(\theta) = V.$
Let $W = \ker(\theta)$. Then $W$ is a left ideal of $A$ and
$V \cong A / W$
as $A$--modules.
Because $A$ is semisimple, every submodule has a complement. Hence
there exists a submodule $U \subseteq A$ such that
$A = W \oplus U.$
It follows that
$A / W \cong U$
as $A$--modules. Therefore, $V$ is isomorphic to a submodule of $A$.
Finally, $A$ acting on itself by left multiplication is precisely the
$\alpha$--regular representation of $G$. Hence $V$ occurs as a direct
summand of the $\alpha$--regular representation.

\end{proof}
For an $\alpha\in Z^2 (G,\C^\times)$, let $\Irr^{\alpha}(G)$ denote the set of all linearly inequivalent
irreducible $\alpha$-representations of $G$ (over $\C$). For $\alpha=1$, we denote the set of all  irreducible inequivalent complex linear representations of $G$ by $\Irr(G)$.

Now, by the above result  we have 
\[
\C^{\alpha}G
\;\cong\;
\bigoplus_{(\rho, V_\rho)\in \Irr^{\alpha}(G)}
m_{\rho}\, V_{\rho},
\qquad m_{\rho}\in \mathbb{Z}_{>0}.
\]
Moreover, by the Artin--Wedderburn Theorem and the general structure theory of semisimple algebras (see \cite[Chapter~1]{Isaacs1994}), it follows that
$m_{\rho}=\dim V_{\rho},  \text{ for every } \rho\in\Irr^{\alpha}(G).$
Hence,
\[
\C^{\alpha}G
\;\cong\;
\bigoplus_{(\rho, V_\rho)\in \Irr^{\alpha}(G)}
(\dim \rho)\, V_{\rho}.
\]

\begin{question}The preceding results lead naturally to the following questions.
\begin{enumerate}
\item
For a fixed $\alpha \in Z^2(G,\C^\times)$,
determine $\Irr^\alpha(G)$.

\item
Determine the union
$\bigcup_{\alpha \in Z^2(G,\C^\times)} \Irr^\alpha(G),$
that is, the collection of all irreducible projective representations
arising from $2$-cocycles. By Lemma \ref{projequiv}, this problem reduces to the study of the 
set
\[
\Proj(G)
:=
\bigcup_{[\alpha] \in H^2(G,\C^\times)} \Irr^\alpha(G).
\]
\end{enumerate}
\end{question}

\medskip

\begin{lemma}
Let $G$ be a finite group. Then the set
\[
\Proj(G)
\;=\;
\bigcup_{[\alpha]\in H^{2}(G,\mathbb{C}^{\times})}
\Irr^{\alpha}(G)
\]
is finite.
\end{lemma}
\begin{proof}
Since $G$ is finite, its Schur multiplier
$H^{2}(G,\mathbb{C}^{\times})$
is a finite abelian group (See Theorem \ref{finite_Schur}). Hence there are only finitely many cohomology
classes $[\alpha]$ of $2$-cocycles on $G$.
Now fix a class $[\alpha]\in H^{2}(G,\mathbb{C}^{\times})$.
Since 
\[
\C^{\alpha}G
\;=\;
\bigoplus_{(\rho, V_\rho)\in \Irr^{\alpha}(G)}
m_{\rho}\, V_{\rho},
\qquad m_{\rho}\in \mathbb{Z}_{>0}.
\]
and $\mathbb{C}^{\alpha}G$ is a finite-dimensional
$\mathbb{C}$-algebra of dimension $|G|$.
So, the semisimple algebra $\mathbb{C}^{\alpha}G$ over $\mathbb{C}$ has only finitely many isomorphism classes of irreducible modules. Therefore, the set
$\Irr^{\alpha}(G)$
is a finite set for each fixed $[\alpha]$.
Since $\Proj(G)$ is a finite union of finite sets, the result follows.

\end{proof}

\subsection{Number of irreducible $\alpha$-representations}

For an ordinary finite-dimensional semisimple algebra, the number of irreducible modules is determined by the dimension of its center. We first recall this classical fact and then discuss its analogue for twisted group algebras.

Let $A$ be a finite-dimensional associative algebra over $\C$. We use the following notation:
\begin{itemize}
    \item $n(A)$ denotes the number of isomorphism classes of irreducible $A$-modules;
    \item $Z(A)$ denotes the center of $A$.
\end{itemize}

It is well known (see \cite[Chapter~1]{Isaacs1994}) that if $A$ is semisimple, then
\[
n(A)=\dim_{\C} Z(A).
\]

Applying this to the group algebra $\C G$, we obtain the following classical results.

\begin{theorem}\label{thm:group-algebra-center}
Let $G$ be a finite group. Then:
\begin{enumerate}
    \item $|\Irr(G)|=\dim_{\C}Z(\C G)=$ number of conjugacy classes of $G$;
    \item if $G$ is nontrivial, then $Z(\C G)\neq \C$.
\end{enumerate}
\end{theorem}

For twisted group algebras, the situation is markedly different. Unlike the ordinary group algebra, the center of a twisted group algebra may be one-dimensional. For example, if $\alpha$ is a nontrivial $2$-cocycle of $\Z/2\Z\oplus\Z/2\Z$, then one can check that
\[
\C^{\alpha}(\Z/2\Z\oplus\Z/2\Z)\cong M_2(\C),
\]
and hence
\[
Z\!\left(\C^{\alpha}(\Z/2\Z\oplus\Z/2\Z)\right)\cong\C.
\]

This naturally raises the following question.
\begin{question}
How can one determine the center of the twisted group algebra $\C^{\alpha}G$?
\end{question}

The answer is given by the notion of an $\alpha$-regular element.

\begin{definition}[$\alpha$-regular element]
Let $G$ be a finite group and let $\alpha\in Z^2(G,\C^\times)$. An element
$g\in G$ is called \emph{$\alpha$-regular} if
\[
\alpha(g,x)=\alpha(x,g)
\qquad\text{for every }x\in C_G(g),
\]
where $C_G(g)$ denotes the centralizer of $g$ in $G$.
\end{definition}

The following theorem is the projective analogue of Theorem~\ref{thm:group-algebra-center}. A proof can be found in \cite[Chapter~3, Section~3.6]{Karpilovsky1}.

\begin{theorem}
Let $G$ be a finite group and let $\alpha\in Z^2(G,\C^\times)$. Then $|\Irr^{\alpha}(G)|=\dim_{\C}Z(\C^{\alpha}G)=$ number of $\alpha$-regular conjugacy classes of $G$.
\end{theorem}

Thus, just as linear irreducible representations are parametrized by the conjugacy classes of $G$, irreducible projective representations with factor set $\alpha$ are parametrized by the $\alpha$-regular conjugacy classes of $G$. This illustrates that $\alpha$-regular elements play the same role in projective representation theory as conjugacy classes do in linear representation theory.

In the next section, we show that the study projective representations of $G$ boils down to understanding the linear representations of a closely related group $G^*$, called the representation group of $G$.
We show the existence of such a group $G^*$ and formulate the relation between the linear representations of $G^*$ with the projective representations of $G$.
\section{Representation Groups: Existence and Characterizations}\label{existence_repgroup}
Let $G$ be a finite group and
$V$ be a finite-dimensional vector space over a field $\F$. Let
\[
1 \longrightarrow A \longrightarrow G^{*} \xrightarrow{\,f\,} G
\longrightarrow 1
\]
be a central group extension, and let
\[
\Gamma : G^{*} \longrightarrow \GL(V)
\]
be a linear representation of $G^{*}$ on $V$. Assume further that for
all $a \in A$, the operator $\Gamma(a)$ is a scalar multiple of the
identity transformation on $V$, say $\Gamma(a)=\lambda_a I_V$ for $\lambda_a \in \F^\times$.
Let $\mu : G \to G^{*}$ be a section of $f$ such that $\mu(1) = 1$, then the mapping
\[
\rho : G \longrightarrow \GL(V), \qquad
\rho(g)=\Gamma(\mu(g)),
\]
is  a projective representation of $G$ as
\begin{eqnarray*}    
\rho(g)\rho(h)&=&\Gamma(\mu(g)\mu(h)\mu(gh)^{-1}\mu(gh))\\
&=& \Gamma(\mu(g)\mu(h)\mu(gh)^{-1})\Gamma(\mu(gh))\\
&=& \lambda_{B(g,h)} \rho(gh) ~~\text{ for } B(g,h)=\mu(g)\mu(h)\mu(gh)^{-1} \in A.
\end{eqnarray*}
We shall refer
to $\rho$ as a \emph{projective representation lifted to $\Gamma$}.
We also say that a projective representation $\rho$ of $G$ can be
\emph{lifted to $G^{*}$} if $\rho$ is lifted to some linear
representation $\Gamma$ of $G^{*}$.\\

\begin{definition}
[Representation group]
Suppose 
\[
1 \longrightarrow A \longrightarrow G^{*} \longrightarrow G
\longrightarrow 1
\]
is a finite central extension with the property that 
 every projective
$\F$-representation of $G$ is projectively equivalent to one that can be
lifted to $G^{*}$. 
We say that $G^{*}$ is a \emph{representation group (or, Schur cover)} of $G$ over $\F$ if
$G^{*}$ satisfies the additional condition
\[
|G^{*}| = |G| \cdot |H^{2}(G,\F^{\times})|.
\] 
\end{definition} 
\begin{remark}
The condition $|G^{*}| = |G| \cdot |H^{2}(G,\F^{\times})|$ in the above definition imposes the minimal possible order on the representation group $G^{*}$.
\end{remark}
\begin{lemma}\label{lift}
With the notation above, an $\alpha$-representation
$\rho : G \to \GL(V)$ is projectively equivalent to one that can be
lifted to $G^{*}$ if and only if
\[
[\alpha] \in Im(\Tra),
\]
where $\Tra : \Hom(A,\F^{\times}) \to H^{2}(G,\F^{\times})$ is the transgression map.
\end{lemma}

\begin{proof}
(\emph{Only if})
 We may assume that $\rho$ itself is lifted to a linear
representation
$\Gamma : G^{*} \longrightarrow \GL(V).$
Then, by Schur's lemma,
$\Gamma(a)=\chi(a)\,I$,  $a \in A$,
for some  $\chi \in \Hom(A,\F^{\times})$.
Let $\mu : G \to G^{*}$ be a section of the projection
$f : G^{*} \to G$ such that
\[
\rho(g)=\Gamma(\mu(g)) \qquad \text{for all } g \in G.
\]
For $x,y \in G$, define
\[
B(x,y)=\mu(x)\mu(y)\mu(xy)^{-1} \in A.
\]
Then for all $x,y \in G$,
\[
\begin{aligned}
\alpha(x,y) I
= \rho(x)\rho(y)\rho(xy)^{-1} = \Gamma(\mu(x))\Gamma(\mu(y))\Gamma(\mu(xy))^{-1} &= \Gamma\!\left(\mu(x)\mu(y)\mu(xy)^{-1}\right) \\
&= \Gamma(B(x,y)) = \chi(B(x,y)) I.
\end{aligned}
\]
Hence $[\alpha]=\Tra(\chi)$, and therefore
$[\alpha] \in Im(\Tra)$.

\medskip
(\emph{If})
Conversely, assume that $[\alpha] \in Im(\Tra)$. We may choose a section
$\mu : G \to G^{*}$
such that, for
$B(x,y)=\mu(x)\mu(y)\mu(xy)^{-1} \in A,$
we have
\[
\alpha(x,y)=\chi(B(x,y))
\qquad \text{for some } \chi \in \Hom(A,F^{\times}).
\]
Every element $x \in G^{*}$ can be written uniquely in the form
$x=a \mu(g)$ with $a \in A$ and $g \in G$. Define a map
$\Gamma : G^{*} \longrightarrow \GL(V)$
by
\[
\Gamma(a \mu(g))=\chi(a)\rho(g).
\]
Then $\Gamma(a)$ is a scalar multiple of the identity for all $a \in A$,
and $\rho(g)=\Gamma(\mu(g))$ for all $g \in G$.
For $x_i=a_i \mu(g_i) \in G^*$, $i=1,2$, with $a_i \in A$ and $g_i \in G$, we have
\[
\begin{aligned}
\Gamma(x_1)\Gamma(x_2)
&= \chi(a_1)\chi(a_2)\rho(g_1)\rho(g_2) = \chi(a_1)\chi(a_2)\alpha(g_1,g_2)\rho(g_1 g_2)= \chi(a_1 a_2 B(g_1,g_2))\rho(g_1 g_2), \\
\Gamma(x_1 x_2)
&= \Gamma(a_1a_2B(g_1,g_2)\mu(g_1g_2))=\chi(a_1 a_2 B(g_1,g_2))\rho(g_1 g_2),
\end{aligned}
\]
so $\Gamma$ is a linear representation of $G^{*}$. 
This completes the proof.

\end{proof}

\begin{theorem}[{\rm Schur, 1907}]
$G^{*}$ is a representation group of $G$ over $\C$ if and only if
the following three conditions hold:
\begin{enumerate}
\item[(i)]
$G^{*}$ has a finite subgroup $A$ such that
\[
A \le Z(G^{*}) \cap [G^{*},G^{*}].
\]
\item[(ii)]
$G \cong G^{*}/A$.
\item[(iii)]

$|A| = |H^{2}(G,\C^{\times})|.$

\end{enumerate}

\end{theorem}

\begin{proof}
First assume that conditions {\rm (i)}--{\rm (iii)} hold. By
{\rm (ii)} and {\rm (iii)}, the group $G^{*}$ has the required order.
We have
$\Hom(A,\C^{\times}) \cong A.$
For the  exact sequence
\[
1 \longrightarrow A \longrightarrow G^{*} \longrightarrow G
\longrightarrow 1,
\]
the associated sequence
\begin{equation}
\Hom(G^{*},\C^{\times})
\xrightarrow{\ \Res\ }
\Hom(A,\C^{\times})
\xrightarrow{\ \Tra\ }
H^{2}(G,\C^{\times})
\tag{$\ast$}
\end{equation}
is exact. Since $A \le [G^{*},G^{*}]$, the image of the restriction map is trivial. Thus the
transgression map $\Tra : \Hom(A,\F^{\times}) \to H^{2}(G,\F^{\times})$ is injective, and hence bijective by virtue of
{\rm (iii)} and the isomorphism $\Hom(A,\C^{\times}) \cong A$. 
Then, by Lemma \ref{lift}, we obtain that $G^{*}$ is a representation group of $G$. 

\medskip
Conversely, assume that $G^{*}$ is a representation group of $G$. Then,
by definition, there exists a finite central extension
\[
1 \longrightarrow A \longrightarrow G^{*} \longrightarrow G
\longrightarrow 1
\]
satisfying conditions {\rm (i)}--{\rm (iii)}, except possibly for the
inclusion $A \le [G^{*},G^{*}]$. By Lemma \ref{lift}, the transgression map is
surjective. Since $|H^{2}(G,\mathbb C^{\times})| = |A| = |\Hom(A, \mathbb C^\times)|,$ therefore the transgression map is
bijective. This implies that $\Res(f)$  is trivial for every $f \in \Hom(G^\ast, \mathbb C^\times).$ Therefore, we must have $A \subseteq [G^\ast, G^\ast].$ 
Hence, the result follows.

\end{proof}

\subsection{Existence of a representation group of  $G$}
Now we move towards the proof of the existence of a  representation group of a finite group $G$ (see Chapter~11 of \cite{Isaacs1994}).
\begin{lemma}
Let $A$ be an (infinite) abelian group and let $Q \leq A$ with $Q$ divisible. Assume that
\[
|A:Q|<\infty .
\]
Then $Q$ is complemented in $A$.
\end{lemma}

\begin{proof}
Use induction on $|A:Q|$. We may assume that $A>Q$ and choose
$a\in A\setminus Q.$
Let
$n=o(aQ)\ \text{in}\ A/Q,$
and 
$u=a^{n}\in Q.$
Since $Q$ is divisible, there exists $v\in Q$ such that
$v^{n}=u.$
Set
$b=av^{-1}.$
Then
$b^{n}=a^{n}v^{-n}=uv^{-n}=1.$
Because
$aQ=bQ,$
it follows that
$n=o(bQ)\ \text{in}\ A/Q,$
and hence
$\langle b\rangle \cap Q=1.$

Now consider
$\overline{A}=A/\langle b\rangle.$
Then
$\overline{Q}=Q\langle b\rangle/\langle b\rangle \cong Q,$
so $\overline{Q}$ is divisible, and
$|\overline{A}:\overline{Q}|
=
|A:Q\langle b\rangle|
<
|A:Q|.$

By the inductive hypothesis, $\overline{Q}$ is complemented in $\overline{A}$. Thus there exists
$\overline{B}\leq \overline{A}$
such that
$\overline{B}\,\overline{Q}=\overline{A}
\qquad\text{and}\qquad
\overline{B}\cap \overline{Q}=1.$

Let $B$ be the inverse image of $\overline{B}$ in $A$. Then
$B\langle b\rangle Q=A$
and
$B\cap Q\langle b\rangle=\langle b\rangle.$

Therefore,
\[
B\cap Q
=
B\cap \bigl(Q\cap Q\langle b\rangle\bigr)
=
B\cap Q\cap \langle b\rangle
=
1,
\]
since $\langle b\rangle\cap Q=1$.
Finally,
$BQ=A,$
so $Q$ is complemented in $A$.

\end{proof}

\begin{theorem}[Schur]\label{finite_Schur}
Let $G$ be a finite group of order $n$.

\begin{enumerate}
    \item Every element of $H^{2}(G,\mathbb{C}^{\times})$ has order dividing $n$.
    
    \item $B^{2}(G,\mathbb{C}^{\times})$ is divisible.
    
    \item Let $f \in Z^{2}(G,\mathbb{C}^{\times})$, and let $m$ be the order of the cohomology class of $f$ in
    $H^{2}(G,\mathbb{C}^{\times})$. Then $f$ is cohomologous to a cocycle of order $m$.
    
    \item The Schur multiplier
        $M(G)=H^{2}(G,\mathbb{C}^{\times})$
    is finite.
    
    \item $B^{2}(G,\mathbb{C}^{\times})$ is complemented in
    $Z^{2}(G,\mathbb{C}^{\times})$.
\end{enumerate}
\end{theorem}

\begin{proof}
\textbf{(1)} 
Let $\alpha \in Z^{2}(G,\mathbb{C}^{\times})$. Since $\alpha$ is a $2$-cocycle,
\[
\alpha(x,y)\alpha(xy,z)
=
\alpha(x,yz)\alpha(y,z)
\]
for all $x,y,z \in G$.
Fix $x,y \in G$ and take the product over all $z \in G$. Then
\[
\prod_{z \in G}\alpha(x,y)\alpha(xy,z)
=
\prod_{z \in G}\alpha(x,yz)\alpha(y,z).
\]
Because left multiplication by $y$ permutes the elements of $G$,
\[
\prod_{z \in G}\alpha(x,z)
=
\prod_{z \in G}\alpha(x,yz).
\]
Hence
\[
\alpha(x,y)^{n}
=
\frac{\prod_{z \in G}\alpha(y,z)}
     {\prod_{z \in G}\alpha(xy,z)}
     \cdot
     \prod_{z \in G}\alpha(x,z).
\]
Define
$g(x)=\prod_{z\in G}\alpha(x,z).$
Then
$\alpha^n(x,y)=\frac{g(x)g(y)}{g(xy)}.$
Therefore $\alpha^{n}$ is a coboundary. Consequently every class in
$H^{2}(G,\mathbb{C}^{\times})$ has order dividing $n$.

\medskip

\textbf{(2)}
Suppose $\mu:G\to \mathbb{C}^{\times}$ is a map such that $\delta\mu \in B^{2}(G,\mathbb{C}^{\times})$, where
$\delta\mu(x,y)=\mu(x)\mu(y)\mu(xy)^{-1}$.
Fix $n\in \mathbb{N}$.
Since $\mathbb{C}^{\times}$ is divisible, there exists a function
$\lambda:G\to \mathbb{C}^{\times}$ such that
$\lambda(g)^{n}=\mu(g)\qquad \text{for all } g\in G.$
Then
$
(\delta\lambda)^{n}
=
\delta(\lambda^{n})
=
\delta\mu.
$
Thus every element of $B^{2}(G,\mathbb{C}^{\times})$ has an $n$-th root in
$B^{2}(G,\mathbb{C}^{\times})$, proving that
$B^{2}(G,\mathbb{C}^{\times})$ is divisible.

\medskip

\textbf{(3)}
Let $f\in Z^{2}(G,\mathbb{C}^{\times})$, and suppose the cohomology class
$[f]$ has order $m$. Then
$[f]^{m}=1,$
so
$f^{m}\in B^{2}(G,\mathbb{C}^{\times})$.
Hence there exists $g:G\to \mathbb{C}^{\times}$ such that
$f(x,y)^{m}=\frac{g(x)g(y)}{g(xy)}.$
By part (2), $B^{2}(G,\mathbb{C}^{\times})$ is divisible, so there exists
a coboundary $\delta h$ such that
$(\delta h)^{m}=f^{m}.$
Therefore
$\left(f(\delta h)^{-1}\right)^{m}=1.$
Set
$\beta=f(\delta h)^{-1}.$
Then $\beta$ is cohomologous to $f$ and has order $m$.

\medskip

\textbf{(4)}
Let
\[
U=\{\alpha\in Z^{2}(G,\mathbb{C}^{\times})\mid \alpha^{n}=1\}.
\]
By part (1), every cohomology class in
$H^{2}(G,\mathbb{C}^{\times})$
contains a representative belonging to $U$. Hence
$
Z^{2}(G,\mathbb{C}^{\times})
=
B^{2}(G,\mathbb{C}^{\times})\,U,
$
and therefore
$|H^{2}(G,\mathbb{C}^{\times})|\le |U|.$
Now $U$ consists of functions
\[
\alpha:G\times G\to \mu_{n},
\]
where $\mu_{n}$ denotes the finite group of $n$-th roots of unity in
$\mathbb{C}^{\times}$. Since $G\times G$ is finite and $\mu_n$ is finite,
the set $U$ is finite. Consequently
$H^{2}(G,\mathbb{C}^{\times})$
is finite.

\medskip

\textbf{(5)}
Since $H^{2}(G,\mathbb{C}^{\times})
=
Z^{2}(G,\mathbb{C}^{\times})/B^{2}(G,\mathbb{C}^{\times})$
is finite by part (4), it is a finite abelian group. By part (2),
$B^{2}(G,\mathbb{C}^{\times})$ is divisible.

A divisible subgroup of an abelian group is a direct summand. Hence,
by the above lemma,
\[
Z^{2}(G,\mathbb{C}^{\times})
=
B^{2}(G,\mathbb{C}^{\times}) \oplus C
\]
for some subgroup $C$. Therefore
$B^{2}(G,\mathbb{C}^{\times})$ is complemented in
$Z^{2}(G,\mathbb{C}^{\times})$.

\end{proof}

\begin{theorem}
Let $G$ be a finite group. Then there exists a finite central extension
\[
1 \longrightarrow A \longrightarrow G^{*}
\stackrel{\pi}{\longrightarrow} G \longrightarrow 1
\]
having the projective lifting property for $G$.
Furthermore, $(G^{*},\pi)$ may be chosen so that
$
A \cong M(G)=H^{2}(G,\mathbb{C}^{\times}),
$
and the corresponding transgression map
$
\Tra: \operatorname{Hom}(A,\mathbb{C}^{\times})
\longrightarrow H^{2}(G,\mathbb{C}^{\times})
$
is an isomorphism. Hence $G^{*}$ is a representation group of $G$.
\end{theorem}

\begin{proof}
Choose a complement $M$ such that
$Z^{2}(G,\mathbb{C}^{\times})=B^{2}(G,\mathbb{C}^{\times}) \oplus M.$
Let
$A=M^{\vee}=\operatorname{Hom}(M,\mathbb{C}^{\times}).$
For $g,h\in G$, define
$\alpha(g,h)\in A$
by
$\alpha(g,h)(\gamma)=\gamma(g,h),
~\gamma\in M.$
We claim that $\alpha\in Z^{2}(G,A)$.
Indeed, for $\gamma\in M$,
\[
(\alpha(g,h)\alpha(gh,k))(\gamma)
=
\alpha(g,h)(\gamma)\,\alpha(gh,k)(\gamma)
=
\gamma(g,h)\gamma(gh,k),
\]
while
\[
(\alpha(g,hk)\alpha(h,k))(\gamma)
=
\gamma(g,hk)\gamma(h,k).
\]
Since $\gamma\in Z^{2}(G,\mathbb{C}^{\times})$, we have
$\gamma(g,h)\gamma(gh,k)
=
\gamma(g,hk)\gamma(h,k).$
Therefore
$
\alpha(g,h)\alpha(gh,k)
=
\alpha(g,hk)\alpha(h,k),
$
showing that $\alpha$ is a $2$-cocycle:
$\alpha\in Z^{2}(G,A).$
Let
\[
1\longrightarrow A\longrightarrow G^{*}
\stackrel{\pi}{\longrightarrow} G\longrightarrow 1
\]
be the central extension corresponding to the cocycle $\alpha$.
We now show that the transgression map
\[
\Tra:
\operatorname{Hom}(A,\mathbb{C}^{\times})
\longrightarrow H^{2}(G,\mathbb{C}^{\times})
\]
is an isomorphism.
Let
$\overline{\gamma}\in H^{2}(G,\mathbb{C}^{\times}),$
and choose the unique representative
$\gamma\in M$
corresponding to $\overline{\gamma}$.
Define
\[
\lambda\in \operatorname{Hom}(A,\mathbb{C}^{\times})
\text{ by }
\lambda(a)=a(\gamma),
\qquad a\in A.
\]
Then
\[
\lambda(\alpha(g,h))
=
\alpha(g,h)(\gamma)
=
\gamma(g,h).
\]
Hence the cocycle corresponding to $\Tra(\lambda)$ is precisely $\gamma$, so
\[
\Tra(\lambda)=\overline{\gamma}.
\]
Thus the transgression map is surjective.
Now,
$
|A|
=
|M|
=
|H^{2}(G,\mathbb{C}^{\times})|.
$
Since
\[
\operatorname{Hom}(A,\mathbb{C}^{\times})
\cong A
\]
for finite abelian groups, the domain and codomain of the transgression map have the same finite order. Therefore surjectivity implies bijectivity, and so
$\Tra
:
\operatorname{Hom}(A,\mathbb{C}^{\times})
{\longrightarrow}
H^{2}(G,\mathbb{C}^{\times})$
is an isomorphism.
Consequently, the extension $(G^{*},\pi)$ has the projective lifting property and is a representation group of $G$.
\end{proof}
Next, we present another proof for existence of representation group of $G$.
    \begin{theorem}[\rm Yamazaki, 1964]
There exists a finite central extension
\[
E:\quad 1 \longrightarrow A \longrightarrow G^{*} \longrightarrow G
\longrightarrow 1
\]
such that  \begin{enumerate}
\item[(i)]
$A \le Z(G^{*}) \cap [G^{*},G^{*}].$
\item[(ii)]
$G \cong G^{*}/A$.
\item[(iii)]

$|A| = |H^{2}(G,\C^{\times})|.$

\end{enumerate}
\end{theorem}

\begin{proof}
Since $H^{2}(G,\C^{\times})$ is a finite abelian group,
\[
H^{2}(G,\C^{\times})
= \langle \alpha_{1} \rangle \times \langle \alpha_{2} \rangle \times \cdots
\times \langle \alpha_{m} \rangle.
\]
For each $i$, choose a cocycle $\alpha_{i}$ such that the values of $\alpha_{i}$ are roots of unity,
$\alpha_{i}$ has finite order, say $d_{i}$, $1 \le i \le m$.
Let $A_{i}$ be the group of all $d_{i}$-th roots of unity in $\C^{\times}$,
and set
$A = A_{1} \times \cdots \times A_{m}.$
Then 
$A \cong H^{2}(G,\C^{\times}).$
Let
$\iota_{i} : A_{i} \hookrightarrow \C^{\times}$
be the natural inclusion, and let
\[
\iota_{i}^{*} : H^{2}(G,A_{i}) \longrightarrow H^{2}(G,\C^{\times})
\]
be the induced homomorphism. Since $\alpha_{i}$ is $A_{i}$-valued, there
exists $\beta_{i} \in Z^{2}(G,A_{i})$ such that
$\iota_{i}^{*}([\beta_{i}]) = \alpha_{i}.$
Let $\beta \in H^{2}(G,A)$ be the image of
$([\beta_{1}],\dots,[\beta_{m}])$ under the natural isomorphism
\[
\prod_{i=1}^{m} H^{2}(G,A_{i}) \cong H^{2}(G,A),
\]
and let
$E:\quad 1 \longrightarrow A \longrightarrow G^{*} \longrightarrow G
\longrightarrow 1$
be a central extension corresponding to $\beta$.
The result will follow once we verify that the
transgression map
$\Tra : \Hom(A,\C^{\times})
\longrightarrow H^{2}(G,\C^{\times})$
associated with $E$ is surjective. For each $i$, define
$\chi_{i} \in \Hom(A,\C^{\times})$ by
$\chi_{i}(a_{1},\dots,a_{m}) = a_{i},
\qquad a_{j} \in A_{j}.$
Then
$
\Tra(\chi_{i}) = \alpha_{i},
\qquad 1 \le i \le m.
$
Since the $\alpha_{i}$ generate $H^{2}(G,\C^{\times})$, the transgression
map is surjective, and the proof is complete.

\end{proof}
The following result describes a representation group of an abelian $p$-group.
\begin{theorem}[\cite{Karpilovsky1}, Theorem 5.4, page 105]\label{thm:2.23}
Let \(G\) be a finite abelian \(p\)-group, say
\[
G = \mathbb{Z}/p^{n_1}\mathbb{Z} \times \cdots \times \mathbb{Z}/p^{n_m}\mathbb{Z},
\quad m \ge 2 \text{ and } n_1 \geq n_2 \geq \cdots \geq n_m >0.
\]
Suppose $\mathbb F$ be an algebraically closed field of characteristic $q \geq 0$ s.t $q \neq p$. Let \(G^{*}\) be the group defined by
\[
G^{*} =
\left\langle g_1,g_2,\ldots,g_m \;\middle|\;
g_i^{\,p^{n_i}} = 1,\; [g_i,[g_j,g_k]] = 1,\;
1 \le i,j,k \le m
\right\rangle.
\]
Then \(G^{*}\) is a representation group of \(G\) over $\F$.
\end{theorem}

\subsection{Bijection between $\Irr(G^*|\chi)$ and $\Irr^\alpha(G)$}
 The following well-known result relates the projective representations of $G$ and the linear ones
of $G^*$ (see \cite[Chapter 3, Lemma 3.1]{Karpilovsky1} and \cite[Theorem 3.2]{PS}).
\begin{theorem}\label{3.2}
Let 
\[
1 \longrightarrow A \longrightarrow G^* \xrightarrow{\pi} G \longrightarrow 1
\]
be a central extension such that $A \subseteq Z(G^*)\cap [G^*, G^*]$ and $A \cong M(G)$  so that $G^*$ is a \emph{representation group} of $G$. Let
$
\chi \in \Hom(A,\mathbb{C}^{\times})$
be such that 
$\Tra(\chi) = \alpha \in Z^2(G,\mathbb{C}^{\times}),$
under the  transgression map
\[
\Tra : \Hom(A,\mathbb{C}^{\times}) \longrightarrow H^2(G,\mathbb{C}^{\times}).
\]
Let 
\[
\Irr(G^*|\chi) = \{\text{irreducible linear representations of $G^*$ lying above $\chi$}\}.
\]
Then, there is a natural \emph{dimension-preserving bijection} 
\[
\Irr(G^*|\chi) \longleftrightarrow \Irr^\alpha(G).
\]
\end{theorem}
\begin{proof}
\textbf{Step 1: From $\alpha$-representations to representations of $G^*$.}

Let $\rho: G \to \mathrm{GL}(V)$ be an element of $\Irr^\alpha(G)$.  
Choose a section $s : G \to G^*$ of $\pi$ (so that $\pi \circ s = \mathrm{id}_G$) with $s(1)=1$, and define
$c(g,h)\in A$ by $c(g,h)=s(g)s(h)s(gh)^{-1}~\text {for } g,h \in G.$  
Since \(\operatorname{Tra}(\chi)=[\chi\circ c]=[\alpha]\), by Lemma \(\ref{projequiv}\), up to replacing \(\alpha\) by a cohomologous cocycle, we may assume that
\[
\alpha(g,h)=\chi(c(g,h))
\qquad\text{for all }g,h\in G.
\]
Every element of $G^*$ can be written uniquely as $a\,s(g), a \in A, g \in G$. Define a map $\tilde{\rho}: G^ \to \mathrm{GL}(V)$ by
\[
\tilde{\rho}(a s(g)) = \chi(a)\,\rho(g), \quad a \in A, \ g \in G.
\]
\emph{Check: $\tilde{\rho}$ is a representation of $G^*$.}

For $a_1 s(g_1), a_2 s(g_2) \in G^*$, we have
$(a_1 s(g_1))(a_2 s(g_2)) = (a_1 a_2 c(g_1,g_2))\, s(g_1 g_2)$. Then
\[
\tilde{\rho}(a_1 s(g_1))\,\tilde{\rho}(a_2 s(g_2)) = \chi(a_1)\rho(g_1)\,\chi(a_2)\rho(g_2)
= \chi(a_1 a_2) \rho(g_1)\rho(g_2).
\]
Since $\rho$ is $\alpha$-projective, we have 
\[
\rho(g_1)\rho(g_2) = \alpha(g_1,g_2)\rho(g_1 g_2) = \chi(c(g_1,g_2)) \rho(g_1 g_2),
\]
by the definition of $\chi$ via the transgression map.  
Hence
\[
\tilde{\rho}(a_1 s(g_1)) \tilde{\rho}(a_2 s(g_2)) 
= \chi(a_1 a_2 c(g_1,g_2)) \rho(g_1 g_2)
= \tilde{\rho}((a_1 s(g_1))(a_2 s(g_2))),
\]
so $\tilde{\rho}$ is indeed a linear representation of $G^*$ lying above $\chi$.  
This gives a map 
\[
\Phi : \Irr^\alpha(G) \longrightarrow \Irr(G^*|\chi).
\]
\medskip
\textbf{Step 2: From representations of $G^*$ to $\alpha$-projective representations.}

Conversely, let $\tilde{\rho} \in \Irr(G^*|\chi)$ be an irreducible
representation lying above $\chi$, so that
\[
\tilde{\rho}(a) = \chi(a)\, \mathrm{id} \quad \text{for all } a \in A.
\]
Define $\rho : G \to \GL(V)$ by
\[
\rho(g) = \tilde{\rho}(s(g)), \quad g \in G,
\]
where $s$ is any section of $\pi$. Then, for $g_1, g_2 \in G$,
\[
\rho(g_1) \rho(g_2) = \tilde{\rho}(s(g_1)) \tilde{\rho}(s(g_2))
= \tilde{\rho}(s(g_1) s(g_2)) 
= \tilde{\rho}(c(g_1,g_2) s(g_1 g_2))
= \chi(c(g_1,g_2)) \rho(g_1 g_2),
\]
so $\rho$ is an $\alpha$-projective representation, where
$\alpha(g_1,g_2) = \chi(c(g_1,g_2))$.
This gives the inverse map
\[
\Psi : \Irr(G^*|\chi) \longrightarrow \Irr^\alpha(G).
\]

\medskip
\textbf{Step 3: Dimension-preserving and bijection.}

By construction, $\Phi$ and $\Psi$ are inverse to each other. Moreover,
since the underlying vector space is unchanged, this bijection preserves
dimensions:
\[
\dim \rho = \dim \tilde{\rho}.
\]
Hence we have a natural dimension-preserving bijection
\[
\Irr(G^*|\chi) \longleftrightarrow \Irr^\alpha(G),
\]
as required.

\end{proof}

\begin{corollary}[Corollary 3.3 of \cite{PS}]\label{cor:3.3}
Let \(A\) be a central subgroup of a finitely generated group \(G^{*}\) such that
\(G^{*}\) is a representation group of \(G = G^{*}/A\).
Then there is a bijection between the sets
\[
\bigcup_{[\alpha] \in H^{2}(G,\mathbb{C}^{\times})} \Irr^{\alpha}(G)
\quad \text{and} \quad
\Irr(G^{*}).
\]
\end{corollary}

\begin{proof}
By the definition of a representation group and the exactness of the sequence
\[
\Hom(G^{*},\mathbb{C}^{\times})
\xrightarrow{\;\Res\;}
\Hom(A,\mathbb{C}^{\times})
\xrightarrow{\;\Tra\;}
H^{2}(G,\mathbb{C}^{\times})
\xrightarrow{\;\Inf\;}
H^{2}(G^{*},\mathbb{C}^{\times}),
\]
the restriction map
\(\Res : \Hom(G^{*},\mathbb{C}^{\times}) \to \Hom(A,\mathbb{C}^{\times})\)
is trivial. Hence \(A \subseteq [G^{*},G^{*}]\).
Since the inflation map \(\Inf\) is trivial, the result follows from
Theorem~\ref{3.2}.
\end{proof}

\begin{corollary}[Corollary 3.4 of \cite{PS}]\label{cor:3.4}
Let \(G\) be a central product of its subgroups \(H\) and \(K\) with
\[
Z = H' \cap K'.
\]
Then every projective representation of \(G\) is obtained from a projective
representation of \(G/Z\) via inflation.\\
\end{corollary}

\begin{example}[
Projective Representations of $\mathbb{Z}/p\mathbb{Z} \times \mathbb{Z}/p\mathbb{Z}$]\label{example_abelian}
Let $G = \mathbb{Z}/p\mathbb{Z} \times \mathbb{Z}/p\mathbb{Z}$, where $p$
is a prime. Our aim is to explicitly describe the complex projective representations of
$G$ by first
constructing a representation group $G^*$ of $G$ over $\mathbb{C}$, and
then using it to determine all projective representations. We proceed
through the following steps. For $p=2$, see Example \ref{example_abelian1}.
\end{example}

\textbf{Step 1: Compute the Schur multiplier $H^2(G,\C^{\times})$.}
By Theorem \ref{directproduct}, it follows that,
for
\[
G = \mathbb{Z}/p\mathbb{Z} \times \mathbb{Z}/p\mathbb{Z}=\langle a \rangle \times \langle b \rangle,
\]
the second cohomology group (Schur multiplier) is
\[
H^2(G,\C^{\times}) \cong \mathbb{Z}/p\mathbb{Z}.
\]
Hence, $|H^2(G,\C^{\times})| = p$. \\

\textbf{Step 2: Determine the order of the representation group.}

If $G^*$ is a representation group of $G$, then by definition
\[
|G^*| = |G| \cdot |H^2(G,\C^{\times})| = p^2 \cdot p = p^3.
\]

\textbf{Step 3: Find a suitable central extension.}

We need a central extension
\[
1 \longrightarrow A \longrightarrow G^* \longrightarrow G \longrightarrow 1
\]
with $|A| = p$ and $A \le Z(G^*) \cap [G^*,G^*]$.  

A well-known example is the \emph{Heisenberg group modulo $p$}:
\[
G^* = \left\{
\begin{pmatrix}
1 & a & c \\
0 & 1 & b \\
0 & 0 & 1
\end{pmatrix}
\;\middle|\; a,b,c \in \mathbb{Z}/p\mathbb{Z} \right\}.
\]

Here, the center is
\[
Z(G^*) = \left\{
\begin{pmatrix}
1 & 0 & c \\
0 & 1 & 0 \\
0 & 0 & 1
\end{pmatrix} \;\middle|\; c \in \mathbb{Z}/p\mathbb{Z} \right\} \cong \mathbb{Z}/p\mathbb{Z}.
\]
Also, $[G^*,G^*] = Z(G^*)$.\\

\textbf{Step 4: Verify the quotient.}

The quotient by the center gives
\[
G^* / Z(G^*) \cong \mathbb{Z}/p\mathbb{Z} \times \mathbb{Z}/p\mathbb{Z} \cong G,
\]
so condition (ii) is satisfied. The order of the center is $p$, matching
$|H^2(G,\C^{\times})|$, so condition (iii) is also satisfied.
\\

\textbf{Step 5: Representation group.}

Hence, the Heisenberg group modulo $p$ is a representation group  of $G = \mathbb{Z}/p\mathbb{Z} \times \mathbb{Z}/p\mathbb{Z}$ over
$\C$. Explicitly, we have the exact sequence
\[
1 \longrightarrow \mathbb{Z}/p\mathbb{Z} \longrightarrow G^* \longrightarrow \mathbb{Z}/p\mathbb{Z} \times \mathbb{Z}/p\mathbb{Z} \longrightarrow 1.\\
\]

\textbf{Step 6: Understand the bijection between $\Irr(G^*|\chi)$ and $\Irr^\alpha(G)$.}
It is easy to check that $G^*$ has the following presentation
\[
G^*=\langle x,y,z \mid x^p=y^p=z^p=1,\; z=[y,x],\;
[x,z]=[y,z]=1\rangle,
\]
where  the center $Z(G^*)=\langle z\rangle$. By Theorem \ref{directproduct}, every cocycle $\alpha_t: G \times G \to \C^\times$, for each $t\in\{0, 1,\dots,p-1\}$, is cohomologous to a cocycle of the form $\alpha_t(a^ib^j, a^kb^l)=\omega^{tjk}, $ where $\omega \in \C^\times$ primitive $p$-th root of unity.
For each $t\in\{0, 1,\dots,p-1\}$, let
$\chi_t\in\Irr(Z(G^*))$ be the  linear character defined by
\[
\chi_t(z)=\omega^t.
\]
Define a section $\mu: G \to G^*$ by $\mu(a^ib^j)=x^iy^j$.
Now consider the map $\Tra: \Hom(\langle z\rangle, \C^\times)\to H^2(G, \C^\times)$. Then we have $$(\Tra(\chi_t))(a^ib^j, a^kb^l)=\chi_t\big(\mu(a^ib^j)\mu(a^kb^l)\mu(a^{i+k}b^{j+l})^{-1}\big)=\chi_t(z^{jk})=\omega^{tjk}.$$
Hence $\Tra(\chi_t)=\alpha_t$. Therefore, by Theorem \ref{3.2} we have 
$$\Irr(G^*|\chi_t)\longleftrightarrow\Irr^{\alpha_t}(G).$$

\textbf{Step 7: Describe $\Irr(G^*|\chi_t)$ via induction.}
If $t=0$, then $\alpha_t=1$ is the trivial cocycle. Consequently,
$\Irr^{\alpha_t}(G)=\Irr(G).$
Since $G$ is abelian, every irreducible representation of $G$ is one-dimensional. Equivalently, under the correspondence
\[
\Irr(G^*|\chi_0)\longleftrightarrow\Irr(G),
\]
the representations in $\Irr(G^*|\chi_0)$ are precisely the one-dimensional linear representations of $G^*$. Therefore, it remains to consider the case $t\neq 0$. Let
$H=\langle y,z\rangle.$
Then $H$ is a maximal abelian normal subgroup of $G^*$ of index $p$. For each
$t\in\{1,\ldots,p-1\}$, define a linear character
$\lambda_t:H\longrightarrow\C^\times$
by
\[
\lambda_t(y)=1,\qquad
\lambda_t(z)=\omega^t.
\]
Consider the induced representation
$\rho_t=\Ind_H^{G^*}(\lambda_t).$
Since $[G^*:H]=p$ and the inertia group of $\lambda_t$ is $H$, the representation $\rho_t$  is irreducible of degree $p$.
Choose the left coset representatives
\[
1,x,x^2,\ldots,x^{p-1}
\]
of $H$ in $G^*$, and let
$e_i=x^i\otimes1,\qquad 0\le i\le p-1,$
be the corresponding basis of the induced module.
The action of $x$ is
\[
\rho_t(x)e_i=e_{i+1},
\]
where the subscripts are taken modulo $p$.
Since
$x^{-1}yx=yz,$
it follows by induction that
$x^{-i}yx^i=yz^i.$
Therefore,
$
\rho_t(y)e_i
=\lambda_t(x^{-i}yx^i)e_i
=\lambda_t(yz^i)e_i
=\omega^{ti}e_i.
$
Finally,
\[
\rho_t(z)e_i
=\lambda_t(z)e_i
=\omega^te_i.
\]
Hence, with respect to the basis
$\{e_0,e_1,\ldots,e_{p-1}\}$,
\[
\rho_t(x)=
\begin{pmatrix}
0&0&\cdots&0&1\\
1&0&\cdots&0&0\\
0&1&\cdots&0&0\\
\vdots&&\ddots&&\vdots\\
0&0&\cdots&1&0
\end{pmatrix},
~
\rho_t(y)=
\operatorname{diag}(1,\omega^t,\omega^{2t},\ldots,\omega^{(p-1)t}),
\text{ and }
\rho_t(z)=\omega^tI.
\]

\textbf{Step 8: Describe $\Irr(G^*|\chi_t)$.}
Let $V=\C^p$ with basis
$e_0,e_1,\ldots,e_{p-1}$.
Define linear operators
\[
X(e_i)=e_{i+1},\qquad
Y(e_i)=\omega^{ti}e_i,
\]
where the subscripts are taken modulo $p$.
Then
$X^p=Y^p=I,\qquad
YX=\omega^tXY.$
Define
\[
\rho_t(x)=X,\qquad
\rho_t(y)=Y,\qquad
\rho_t(z)=\omega^tI.
\]
These matrices satisfy the defining relations of $G^*$, so
$\rho_t$ is a representation of $G^*$ of degree $p$.
Moreover,
$\rho_t(z)=\chi_t(z)I,$
and hence
$\rho_t\in\Irr(G^*|\chi_t).$
Since $G^*$ has $p^2$ one-dimensional characters and
$$p^2+\sum_{t=1}^{p-1} dim^{2} \rho_t=p^3=|G^*|,$$ we have
$\Irr(G^*|\chi_t)=\{\rho_t\},$
for each nontrivial central character $\chi_t$.\\

\textbf{Step 9: The corresponding projective representations.}

Let
\[
\pi:G^*\longrightarrow G
\]
be the natural quotient map.
By Theorem~\ref{3.2}, there is a bijection
\[
\Irr(G^*|\chi_t)
\longleftrightarrow
\Irr^{\alpha_t}(G).
\]
Under this correspondence, the linear representation $\rho_t$
induces the irreducible projective representation
\[
\widetilde{\rho}_t:G\rightarrow\GL_p(\C),
\text{ 
given on the generators of $G$ by
 }
\widetilde{\rho}_t(a)=X,~~
\widetilde{\rho}_t(b)=Y,
\]
where
\[
X=
\begin{pmatrix}
0 & 0 & \cdots & 0 & 1\\
1 & 0 & \cdots & 0 & 0\\
0 & 1 & \cdots & 0 & 0\\
\vdots & \ddots & \ddots & \vdots & \vdots\\
0 & 0 & \cdots & 1 & 0
\end{pmatrix},
\qquad
Y=
\begin{pmatrix}
1&0&\cdots&0\\
0&\omega^t&\cdots&0\\
0&0&\ddots&0\\
0&0&\cdots&\omega^{t(p-1)}
\end{pmatrix}.
\]
They satisfy
\[
\widetilde{\rho}_t(a)\widetilde{\rho}_t(b)
=\omega^{-t}
\widetilde{\rho}_t(b)\widetilde{\rho}_t(a),
\text{ so  }
\widetilde{\rho}_t(g)\widetilde{\rho}_t(h)
=\alpha_t(g,h)\widetilde{\rho}_t(gh),
\]
for all $g,h\in G$.
Hence $\widetilde{\rho}_t$ is an irreducible projective representation of
$G$ associated with the cohomology class
$[\alpha_t]\in H^2(G,\C^\times)$.

In the next section, we study some general tools to construct the irreducible projective representations of $G$ from its subgroups.

\section{Induced representations, Mackey's Results, and  Clifford Theory}\label{Induced representations, Mackey's Results, and  Clifford Theory}
Projective representations can be constructed using three fundamental operations:
\begin{enumerate}
    \item Restriction to a subgroup,
    \item Extension from a subgroup, and
    \item Induction from a subgroup.
\end{enumerate}
These methods are especially effective when the subgroup is normal. Their study is governed by \emph{Clifford theory}, originally developed for linear representations by Clifford and later extended to projective representations by Mackey.

In this section, we introduce induced projective representations and define conjugate representations and inertia groups. We then state Mackey's decomposition theorem, Nakayama's reciprocity theorem, and discuss the behavior of restriction. The theory developed here closely parallels that of linear representations and provides fundamental tools for constructing and studying projective representations. Although we have omitted the proofs of the results, they can be found in \cite[Chapter~5]{Karpilovsky1}.
\begin{definition}[Induced Representations]
    Let \(H\) be a subgroup of a group \(G\), and let \(\alpha \in Z^{2}(G,\C^{\times})\). We denote by \(\alpha\) also its restriction to \(H\). If \(W\) is a \(\C^{\alpha}H\)-module, then
\[
W^{G}=\C^{\alpha}G\otimes_{\C^{\alpha}H}W
\]
is a \(\C^{\alpha}G\)-module, called the \emph{module induced} from \(W\) (or from \(H\) to \(G\)).  Throughout these notes, we use the notation \(W^G\) to denote the induced module \(\operatorname{Ind}_H^G(W)\).
\end{definition}

Suppose that  \(\alpha\in Z^2(G,\C^\times)\).
Let \(H\leq G\) and let \(W\) be a \(\C^{\alpha}G\)-module.
By restricting the cocycle \(\alpha\) and the action of \(G\) on \(W\) to \(H\),
we obtain a \(\C^{\alpha}H\)-module, denoted by \(W_H\), called the
\emph{restriction} of \(W\) to \(H\).

If \((V,\rho_V)\) and \((W,\rho_W)\) are \(\alpha\)-projective representations of \(G\), then
\[
\Hom_{\C^\alpha G}(V,W)
=
\left\{
f\in\Hom_{\C}(V,W)
\;\middle|\;
f\circ\rho_V(g)=\rho_W(g)\circ f,\ \forall\, g\in G
\right\}.
\]
\begin{theorem}[Mackey, 1951]
Let \(V\) be a \(\C^{\alpha}H\)-module. Then
\[
\Hom_{\C^{\alpha}H}(\C^{\alpha}G, V) \;\cong\; V^{G}.
\]
\end{theorem}

\begin{theorem}
Let \(H\) be a subgroup of \(G\), let \(V\) be a \(\C^{\alpha}H\)-module,
and let \(W\) be a \(\C^{\alpha}G\)-module. Then:
\begin{enumerate}
\item
\[
\Hom_{\C^{\alpha}G}(V^{G}, W)
\;\cong\;
\Hom_{\C^{\alpha}H}(V, W_H),
\]
\item
\[
\Hom_{\C^{\alpha}G}(W, V^{G})
\;\cong\;
\Hom_{\C^{\alpha}H}(W_H, V).
\]
\end{enumerate}
\end{theorem}

\begin{theorem}[Frobenius Reciprocity]
Let \(H\) be a subgroup of \(G\)
and let \(V\) and \(W\) be irreducible \(\C^{\alpha}H\)- and
\(\C^{\alpha}G\)-modules respectively.
Then the multiplicity of \(V\)
as an irreducible constituent of \(W_H\) equals the multiplicity of \(W\)
as an irreducible constituent of \(V^{G}\).
\end{theorem}
Let \(N\) be a normal subgroup of \(G\). Given an \(\F^{\alpha}N\)-module \(V\) and
\(g\in G\), we write \({V}^{g}\) for the \(\F^{\alpha}N\)-module whose underlying
vector space is \(V\) and on which the elements \(\lambda\in \F^{\alpha}N\) act
according to the rule
\[
\lambda * v=(u_g^{-1}\lambda u_g)v,
\qquad \text{for all } v\in V.
\]
We say that two \(\F^{\alpha}N\)-modules \(V\) and \(W\) are
\(G\)-conjugate if \(W\cong {V}^{g}\) for some \(g\in G\). Since
\(G\)-conjugacy is an equivalence relation, the set of all
\(\F^{\alpha}N\)-modules is a disjoint union of \(G\)-conjugacy classes.
Recall that
\[
H=\{\,g\in G\mid {V}^{g}\cong V\,\}
\]
is a subgroup of \(G\) containing \(N\). As usual, we refer to \(H\) as the
\emph{inertia group} of \(V\). If \(H=G\), then \(V\) is said to be
\(G\)-invariant. From the definition of \({V}^{g}\), it follows that \(V\) is
simple (semisimple, indecomposable) if and only if \({V}^{g}\) is simple
(semisimple, indecomposable).

If \(\rho:N\rightarrow \operatorname{GL}(V)\) is an
\(\alpha\)-representation of \(N\) afforded by \(V\), then we write
\({\rho}^{g}\) for the \(\alpha\)-representation of \(N\) afforded by
\({V}^{g}\). Since for any \(n\in N\),
\[
u_g^{-1}\,u_n\,u_g
=\alpha(n,g)\alpha^{-1}(g,g^{-1}ng)\,
u_{g^{-1}ng},
\]
it follows from the definition that
\[
{\rho}^{g}(n)
=\alpha(n,g)\alpha^{-1}(g,g^{-1}ng)\,
\rho(g^{-1}ng).
\]
\begin{theorem}[Subgroup Theorem]
Let $H$ and $L$ be subgroups of $G$, and let $T$ be a set of
double coset representatives for $(L,H)$ in $G$.
For $\alpha \in Z^{2}(G,\mathbb{C}^{\times})$ and a
$\mathbb{C}^{\alpha}H$-module $V$, let $V^{t}$ denote the conjugate
module, which is a $\mathbb{C}^{\alpha}(tHt^{-1})$-module, and let
$W_t$ be the restriction of $V^{t}$ to
$\mathbb{C}^{\alpha}(tHt^{-1} \cap L)$.
Then
\[
  (V^{G})_L \;\cong\; \bigoplus_{t \in T} (W_t)^{L}.
\]
\end{theorem}
Let \(U\) and \(V\) be \(\C^{\alpha}G\)-modules. The \emph{intertwining number}
of \(U\) and \(V\), denoted by \(i(U,V)\), is defined by
\[
i(U,V)=\dim_\C\operatorname{Hom}_{\C^{\alpha}G}(U,V).
\]
Let \(V\) be a simple
\(\C^{\alpha}G\)-module. We say that a nonnegative integer \(m\) is the
\emph{multiplicity} of \(V\) as a simple constituent of \(U\) if a decomposition
of \(U\) into a direct sum of simple modules contains exactly \(m\) submodules
isomorphic to \(V\). Note that 
$m=i(U,V).$
\begin{theorem}[Intertwining Number Theorem]
Let \(H_1\) and \(H_2\) be subgroups of \(G\), and let \(T\) be a set of
double coset representatives for \((H_1,H_2)\) in \(G\).
For \(\alpha \in Z^{2}(G,\C^{\times})\), let \(V_i\) be a
\(\C^{\alpha}H_i\)-module for \(i=1,2\).
For each \(t \in T\), let \(W_1\) and \(W_2^{(t)}\) denote the restrictions
of \(V_1\) and \(V_2^{(t)}\) to \(\C^{\alpha}(H_1 \cap tH_2t^{-1})\) respectively.
Then
\[
i(V_1^{G}, V_2^{G})
\;=\;
\sum_{t \in T} i(W_1, W_2^{(t)}).
\]
\end{theorem}

\subsection{Clifford Theory}
 The results presented in this section can be found in \cite[Chapter 6]{Karpilovsky1}.
\begin{theorem}
Let \(V\) be an irreducible
\(\C^{\alpha}G\)-module.
Let \(U\) be an irreducible \(\C^{\alpha}N\)-submodule of \(V_N\),
and let \(H\) be the inertia group of \(U\) in $G$. 
Let \(W\) be the sum of all submodules of \(V_N\) isomorphic to \(U\).
Then there exists a positive integer \(e\) such that:
\begin{enumerate}
\item
\[
V_N \;\cong\; e\bigl(U^{g_1} \oplus \cdots \oplus U^{g_n}\bigr),
\]
where \(\{g_1,\dots,g_n\}\) is a left transversal of \(H\) in \(G\),
and the $G$-conjugates \(U^{g_i}\) are pairwise non-isomorphic irreducible
\(\C^{\alpha}N\)-modules.
In particular, \(V_N\) is completely reducible.
\item
\(W\) is an irreducible \(\C^{\alpha}H\)-module satisfying
\[
W_N \cong eU,
\qquad
V \cong W^{G}.
\]
\end{enumerate}
\end{theorem}

\begin{theorem}
Let \(V\) be an absolutely irreducible \(G\)-invariant
\(\C^{\alpha}N\)-module. Let $Q = G/N$. 
Then there exists a cocycle \(w = w_G(V) \in Z^{2}(Q, F^{\times})\)
such that, for \(\beta = \alpha \cdot \Inf(w)\),
the module \(V\) extends to a \(\C^{\beta}G\)-module.
Moreover, if \(\beta_i = \alpha \cdot \Inf(w_i)\), \(w_i \in Z^{2}(Q,F^{\times})\),
for \(i=1,2\), and if \(V\) extends to both \(\C^{\beta_1}G\)- and
\(\C^{\beta_2}G\)-modules, then \(w_1\) and \(w_2\) are cohomologous.
\end{theorem}

\begin{theorem}
Let \(V\) be an absolutely irreducible \(G\)-invariant
\(\C^{\alpha}N\)-module.
Then \(V\) extends to a \(\C^{\alpha}G\)-module if and only if
\(w = w_G(V)\) is a coboundary.
\end{theorem}

In the next section we discuss the role of projective representations of certain groups in determining the linear representations of a group having a proper normal subgroup.
\section{Applications of projective representations to Linear representations}\label{Applications of projective representations to Linear representations}
We recall the following form of Clifford's theorem from \cite[Theorem 6.11]{Isaacs1994}.
\begin{theorem}[Clifford Theory]
Let $N \lhd G$ be a normal subgroup and let $\rho \in \Irr(N)$.
Denote by
\[
T(\rho)=\{\, g\in G \mid \rho^{g}\cong \rho \,\}
\]
the inertia subgroup of $\rho$ in $G$.
Define the sets
\[
\Irr(T(\rho) \mid \rho)=\left\{
\theta \in \Irr\!\left(T(\rho)\right)
\;\middle|\;
\bigl\langle \Res^{T(\rho)}_{N}\theta,\rho \bigr\rangle \neq 0
\right\}
\]
and
\[
\Irr(G \mid \rho)=\left\{
\pi \in \Irr(G)
\;\middle|\;
\bigl\langle \Res^{G}_{N}\pi,\rho \bigr\rangle \neq 0
\right\}.
\]
Then the map
\[
\theta \longmapsto \Ind_{T(\rho)}^{G}\theta
\]
defines a bijection from $\Irr(T(\rho) \mid \rho)$ onto $\Irr(G \mid \rho)$.
\end{theorem}
The following result illustrates how projective representations naturally arise in the study of linear representations.
\begin{theorem}[Theorem 11.2 of \cite{Isaacs1994}]
\label{thm:clifford-projective}
Let $N \trianglelefteq G$ and suppose $\vartheta$ is an irreducible
$\mathbb{C}$-representation of $N$ whose character is $G$-invariant.
Then there exists a projective $\mathbb{C}$-representation
\[
\rho : G \longrightarrow GL(V)
\]
such that for all $n \in N$ and $g \in G$ the following hold:
\begin{enumerate}
\item[(a)] $\rho(n) = \vartheta(n)$;
\item[(b)] $\rho(ng) = \vartheta(n)\rho(g)$;
\item[(c)] $\rho(gn) = \rho(g)\vartheta(n)$.
\end{enumerate}
Moreover, if $\rho_0$ is another projective representation of $G$
satisfying {\rm(a)}, {\rm(b)}, and {\rm(c)}, then
\[
\rho_0(g) = \lambda(g)\rho(g)
\]
for some function $\lambda : G \to \mathbb{C}^{\times}$ which is
constant on cosets of $N$.
\end{theorem}

\begin{proof}
For $g \in G$ and $n \in N$, define a representation $\vartheta^{g}$ of $N$ by
\[
\vartheta^{g}(n) := \vartheta(gng^{-1}).
\]
Since the character of $\vartheta$ is $G$-invariant, the representations
$\vartheta$ and $\vartheta^{g}$ are equivalent for all $g \in G$.
Hence, for each $g \in G$, there exists a nonsingular matrix $P_g$ such that
\[
P_g \vartheta(n) P_g^{-1} = \vartheta(gng^{-1})
\qquad \text{for all } n \in N.
\]

Choose a transversal $T$ for $N$ in $G$, that is, a set of coset
representatives such that $1 \in T$ and every $g \in G$ can be written
uniquely as $g = nt$ with $n \in N$ and $t \in T$.
For each $t \in T$, fix a nonsingular matrix $P_t$ satisfying
\[
P_t \vartheta(n) P_t^{-1} = \vartheta(tnt^{-1})
\quad \text{for all } n \in N,
\]
and take $P_1 = I$.
Define a map
$\rho : G \longrightarrow GL(V)$
by
$\rho(nt) := \vartheta(n) P_t,\qquad n \in N,\ t \in T.$
We verify the required properties.

\smallskip
\noindent\textbf{(a)}
For $n \in N$, since  $P_1 = I$, we have
$\rho(n) = \vartheta(n).$

\smallskip
\noindent\textbf{(b)}
For $g=n't \in G$ and $n \in N$, 
\[
\rho(ng)
= \rho(nn't)
= \vartheta(nn') P_t
= \vartheta(n)\vartheta(n')P_t=\vartheta(n)\rho(g).
\]

\smallskip
\noindent\textbf{(c)}
Let $g=nt\in G$ and $n' \in N$. Then
\begin{eqnarray*}
\rho(gn')
= \rho(ntn')=\rho(ntn't^{-1}t)= \vartheta(ntn't^{-1})P_t
= \vartheta(n)\vartheta(tn't^{-1})P_t= \vartheta(n)\vartheta^{t}(n')P_t
&=& \vartheta(n)P_t\vartheta(n')\\
&=&\rho(g)\vartheta(n').
\end{eqnarray*}
Thus $\rho(gn')= \rho(g)\vartheta(n')$ for all $g \in G$, $n' \in N$.
We also have $$\rho(g)\vartheta(n)=\rho(gn)=\rho(gng^{-1}.g)=\vartheta^{(g)}(n)\rho(g).$$
Finally, for $g,h \in G$ and $n \in N$, we have
\[
\rho(g)\rho(h)\vartheta(n)\rho(h)^{-1}\rho(g)^{-1}
= \vartheta(ghnh^{-1}g^{-1})=\vartheta^{gh}(n)=\rho(gh)\vartheta(n)\rho(gh)^{-1},
\]
Thus $\rho(gh)^{-1}\rho(g)\rho(h)$ commutes with $\vartheta(n)$ for all $n \in N$.
Since $\vartheta$ is irreducible, Schur's Lemma implies that
$\rho(gh)^{-1}\rho(g)\rho(h)=\alpha(g,h)I$ is a scalar matrix.
Hence $\rho$ is a projective representation of $G$.

\medskip

From properties (a), (b), and (c), we deduce that for all $g \in G$ and
$n \in N$,
$$\rho_0(g)\vartheta(n)=\rho_0(gn)=\rho_0(gng^{-1}.g)=\vartheta^{(g)}(n)\rho_0(g).$$

Now suppose $\rho_0$ is another projective representation satisfying
{\rm(a)}, {\rm(b)}, and {\rm(c)}.
Then for each $g \in G$,
we have
\[
\rho_0(g)^{-1}\rho(g) \vartheta(n) \rho(g)^{-1} \rho_0(g)=\rho_0(g)^{-1} \vartheta^{(g)}(n) \rho_0(g)=\vartheta(n).
\]
 and hence by Schur's lemma
$\rho_0(g) = \lambda(g)\rho(g)$
for some $\lambda(g) \in \mathbb{C}^{\times}$.
Moreover, for $n \in N$,
\[
\rho_0(gn)
= \rho_0(g)\rho_0(n)
= \rho(g)\lambda(g)\vartheta(n)
= \rho(gn)\lambda(g),
\]
which shows that $\lambda(gn) = \lambda(g)$.
Therefore, $\lambda$ is constant on cosets of $N$.

\end{proof}

\begin{theorem}[Theorem 11.7 of \cite{Isaacs1994}]
Let $N \lhd G$ and let $\vartheta$ be an irreducible complex representation
of $N$ with $G$-invariant character. Let $\rho$ be a projective
representation of $G$ satisfying conditions {\rm(a)}, {\rm(b)}, and {\rm(c)}
of Theorem \ref{thm:clifford-projective} whose corresponding cocycle is $\alpha$, i.e.,
\[
\rho(g)\rho(h) = \alpha(g,h)\rho(gh),
\qquad g,h \in G.
\]
Define a function
\[
\beta : (G/N)\times(G/N) \longrightarrow \mathbb{C}^{\times}
\quad \text{by} \quad
\beta(gN,hN) = \alpha(g,h).
\]
Then:
\begin{enumerate}
\item $\beta$ is well-defined and lies in $Z^{2}(G/N,\mathbb{C}^{\times})$;
\item the cohomology class $[\beta] \in H^{2}(G/N,\mathbb{C}^{\times})$
depends only on $\vartheta$;
\item $\vartheta$ is extendible to $G$ if and only if $[\beta]=1$.
\end{enumerate}
\end{theorem}

\begin{proof}
We first show that $\beta$ is well-defined.
Let $g,h \in G$ and $n_1,n_2 \in N$. Since $\rho$ satisfies
$\rho(gn)=\rho(g)\rho(n)$ and $\rho(ng)=\rho(n)\rho(g)$, we have
\[
\rho(gn_1)\rho(hn_2)
= \rho(g)\rho(n_1)\rho(h)\rho(n_2)
= \rho(g)\rho(h)\rho(n_1^{h}n_2),
\]
where $n_1^{h}=h^{-1}n_1h \in N$.
Using the projective relation,
$\rho(g)\rho(h) = \alpha(g,h)\rho(gh),$
and again applying property (c),
$\rho(gh)\rho(n_1^{h}n_2) = \rho(ghn_1^{h}n_2).$
Thus
\[
\rho(gn_1)\rho(hn_2) = \alpha(g,h)\rho(ghn_1^{h}n_2),
\]
which shows
$\alpha(gn_1,hn_2) = \alpha(g,h).$
Hence $\beta(gN,hN)=\alpha(g,h)$ is independent of the choice of coset
representatives, and $\beta$ is well-defined.
Next, since $\alpha$ is a $2$-cocycle on $G$, for all $g,h,k \in G$,
\[
\alpha(g,h)\alpha(gh,k) = \alpha(h,k)\alpha(g,hk).
\]
which gives
\[
\beta(gN,hN)\beta(ghN,kN)
= \beta(hN,kN)\beta(gN,hkN),
\]
so $\beta \in Z^{2}(G/N,\mathbb{C}^{\times})$.

We now show that the cohomology class of $\beta$ depends only on
$\vartheta$.
If $\rho_1$ and $\rho_2$ are two projective representations satisfying
conditions {\rm(a)}, {\rm(b)}, and {\rm(c)}, then by above Theorem there
exists a function
\[
\lambda : G \longrightarrow \mathbb{C}^{\times}
\]
constant on cosets of $N$ such that
\[
\rho_2(g) = \lambda(g)\rho_1(g).
\]
Let $\alpha_1,\alpha_2$ be the corresponding  cocycles. Then
\[
\alpha_2(g,h)
= \lambda(g)\lambda(h)\lambda(gh)^{-1}\alpha_1(g,h).
\]
Since $\lambda$ is constant on cosets of $N$, it induces a function
$\overline{\lambda} : G/N \to \mathbb{C}^{\times}$, and hence
$\beta_1$ and $\beta_2$ differ by a coboundary in
$Z^{2}(G/N,\mathbb{C}^{\times})$.
Therefore $[\beta]$ depends only on $\vartheta$.

Finally, suppose that $\vartheta$ extends to a linear representation
$\widetilde{\vartheta}$ of $G$. Then we may take
\[
\rho(g) = \widetilde{\vartheta}(g),
\]
which is a linear 
representation. Thus $\alpha(g,h)=1$ for all $g,h$, and hence
$\beta=1$.
Conversely, if $[\beta]=1$, then $\beta=\delta f$ for some
$f : G/N \to \mathbb{C}^{\times}$. Inflating $f$ to $G$ and modifying
$\rho$ by a suitable scalar function, we obtain a projective
representation with trivial factor set. Hence $\rho$ becomes a
linear representation extending $\vartheta$.
Thus $\vartheta$ is extendible if and only if $[\beta]=1$.

\end{proof}

\medskip
The following result demonstrates the role of projective representations in completing the study of the linear representations of a group.
\begin{theorem}[Clifford correspondence for $G$-invariant modules]
Let $N \lhd G$ and let $\vartheta$ be an irreducible complex linear representation of $N$
whose character is $G$-invariant. Let
\[
\beta \in Z^{2}(G/N,\mathbb{C}^{\times})
\]
be the cocycle associated with $\vartheta$ such that $\vartheta$ extends to an $\Inf(\beta)$-representation  $\rho$ of $G$ (by the above results).
Then the set
\[
\Bigl\{\, \Inf_{G/N}^{G}(U)\,\otimes\, \rho
\;\Bigm|\;
U \in \Irr^{\beta^{-1}}(G/N)
\,\Bigr\}
\]
is a complete list of linearly inequivalent irreducible complex
representations of $G$ lying above $\vartheta$.
Moreover,  the correspondence
\[
U \longleftrightarrow \Inf_{G/N}^{G}(U)\otimes\rho
\]
is a  bijection between $$\Irr^{\beta^{-1}}(G/N) \longleftrightarrow \Irr(G\mid \vartheta).$$
\end{theorem}

\begin{proof}
    See \cite[Theorem 3.1, p.~209]{Karpilovsky3} for a proof.
\end{proof}

\section{Further Discussions and Questions}\label{Further Discussions and Questions}
In this section, we briefly discuss several topics related to projective representations that lie beyond the scope of these notes. Although these topics are not treated in detail, they constitute important and more advanced aspects of the theory. Our aim is to provide a brief overview that may serve as a starting point for readers interested in exploring them further.

\subsection{Relations between Twisted Group Algebras and Ordinary Group Algebras}
We begin by describing an important connection between twisted group algebras and ordinary group algebras. The material presented in this section is based on \cite[Chapter~3, Section~2]{Karpilovsky1}.

Let $\F$ be a field and $G$ a group. The 
augmentation ideal
$I(G)$ of the group algebra $\F G$ is defined as the kernel of the $\F$-algebra homomorphism
\[
\varepsilon : \F G \longrightarrow \F
\]
defined by $\varepsilon(\sum_{g\in G} c_g g)=\sum c_g$. Explicitly,
\[
I(G)=\left\{\sum_{g\in G} a_g g \in \F G \;\middle|\; \sum_{g\in G} a_g =0 \right\}.
\]
Since
$\sum_{g\in G} a_g g = \sum_{g\in G} a_g (g-1)+\sum_{g\in G} a_g .1,$
it follows that, as an $\F$-vector space, $I(G)$ has a basis consisting of the elements
\[
\{\, g-1 \mid 1 \neq g \in G \,\}.
\]
Let $N$ be a normal subgroup of $G$. Then for all $n \in N$ and $g \in G$,
\[
(n-1)g = g(g^{-1}ng - 1), ~g(n-1) = (gng^{-1} - 1)g
\]
and since $g^{-1}ng \in N$, we have $\F G \cdot I(N)=I(N)\cdot \F G$. Hence $\F G \cdot I(N)$ is in fact a two-sided ideal of $\F G$.
It is a standard fact that the natural homomorphism $G \to G/N$ induces an $\F$-algebra homomorphism
\[
\F G \longrightarrow \F(G/N),
\]
whose kernel is precisely $FG \cdot I(N)$. In particular,
\[
\F G / \F G \cdot I(N) \cong \F (G/N).
\]
The following result generalizes this fact to twisted group algebras.

\begin{theorem}
Let $N$ be a normal subgroup of $G$, let $\alpha \in Z^{2}(G,\F^{\times})$, and let
$\beta \in Z^{2}(G/N,\F^{\times})$. 
Let $\{u_g \mid g \in G\}$ and $\{v_{y} \mid y \in G/N\}$ be bases of $\F^{\alpha}G$  and $\F^{\beta}(G/N)$ respectively.
\begin{enumerate}
\item[(i)]
The natural map $u_g \mapsto v_{gN}$ extends to an $\F$-algebra homomorphism
\[
\F^{\alpha}G \longrightarrow \F^{\beta}(G/N)
\]
if and only if $\alpha = \Inf (\beta)$.

\item[(ii)]
If $\alpha = \Inf (\beta)$, then the kernel of the above homomorphism is
$\F^{\alpha}G \cdot I(N),$
where $I(N)$ is the augmentation ideal of $\F^{\alpha} N$. In particular,
$\F^{\alpha}G \big/ \F^{\alpha}G \cdot I(N) \cong \F^{\beta}(G/N).$
\end{enumerate}
\end{theorem}

\begin{proof}
\textup{(i)}
For any $g \in G$, the map $u_g \mapsto v_{gN}$ extend by $\F$-linearity to a map
$f : \F^{\alpha}G \longrightarrow \F^{\beta}(G/N).$
It suffices to show that for all $u_x,u_y \in G$,
$f(u_xu_y)=f(u_x)f(u_y)
\quad\text{if and only if}\quad
\alpha=\Inf \beta.$
Since
\[
f(u_xu_y)=\alpha(x,y)f(u_{xy})=\alpha(x,y)\,v_{xyN}
\text{ and }
f(u_x)f(u_y)=v_{xN} \cdot v_{yN}=\beta(xN,yN)\,v_{xyN},
\]
the assertion follows.

\medskip
\textup{(ii)}
Assume that $\alpha=\Inf \beta$, and let
$f : \F^{\alpha}G \longrightarrow \F^{\beta}(G/N)$
be the homomorphism defined in part~\textup{(i)}. Then for all $n \in N$,
$f(u_n-u_1)=0,$
so $u_n-u_1 \in \ker f$. Hence $I(N)\subseteq \ker f$, and therefore
\[
\F^{\alpha}G \cdot I(N)\subseteq \ker f.
\]

Let $T$ be a transversal for $N$ in $G$, and let $S$ be the $\F$-linear span of the elements
$\{u_t \mid t \in T\}$. We next show that
\begin{equation}
\F^{\alpha}G = S + \F^{\alpha}G \cdot I(N).
\tag{$\ast$}
\end{equation}
To verify this, it suffices to show that each $u_g$ lies in
$S + \F^{\alpha}G \cdot I(N)$. Write $g = tn$ for some $t \in T$ and $n \in N$.
Then
$u_g = u_{tn} = \alpha(t,n)^{-1}\, u_t \cdot u_n
      = \alpha(t,n)^{-1} u_t
        + \alpha(t,n)^{-1} u_t(u_n-u_1),$
which shows that $u_g \in S + \F^{\alpha}G \cdot I(N)$. Hence $(\ast)$ holds.
Now let $x \in \ker f$. By $(\ast)$, we may write
\[
x = \sum_{i=1}^{r} \lambda_i u_{t_i} + y,
\]
where $\lambda_i \in F$, $t_i \in T$, and $y \in F^{\alpha}G \cdot I(N)$.
Since $y \in \ker f$, we obtain
$f(x)=\sum_{i=1}^{r} \lambda_i v_{t_i N} = 0.$
As the elements $\{v_{tN} \mid t \in T\}$ form an $\F$-basis of $\F^{\beta}(G/N)$,
it follows that $\lambda_1=\cdots=\lambda_r=0$, and hence
$x \in \F^{\alpha}G \cdot I(N).$
Thus
$\ker f = \F^{\alpha}G \cdot I(N),$
and the result follows.

\end{proof}
The next theorem deals with a more involved situation.
\begin{theorem}
Let
\[
1 \longrightarrow A \longrightarrow H \longrightarrow G \longrightarrow 1
\]
be a central group extension. Let 
$\chi \in \Hom(A,\F^{\times})$, and 
$I$ be the kernel of the $\F$-algebra homomorphism
$\F A \longrightarrow \F$
induced by $\chi$. Denote by $\alpha$ any $2$-cocycle whose cohomology
class is the image of $\chi$ under the transgression map
$\Tra:\Hom(A,\F^{\times}) \longrightarrow H^{2}(G,\F^{\times}).$
If $L = \F H \cdot I$, then
\[
\F H/L \cong \F^{\alpha}G.
\]
Conversely, any twisted group algebra $\F^{\alpha}G$ arises in this
manner.
\end{theorem}

\begin{proof}
Since $A$ is a central subgroup of $H$, we have
\[
\F H \cdot I = I \cdot \F H,
\]
and hence $L$ is a two-sided ideal of $\F H$.
Suppose $\alpha=\Tra(\chi)$. Then there exists a section
\[
\mu : G \longrightarrow H
\]
of the natural projection $H \to G$ such that
\[
\alpha(x,y)
= \chi\!\left(\mu(x)\mu(y)\mu(xy)^{-1}\right)
\qquad \text{for all } x,y \in G.
\]
We shall show that $\{\mu(g) + L \mid g \in G\}$ is an $\F$-basis of $\F H/L$. We have
that for all $x,y \in G$,
\[
(\mu(x) + L)(\mu(y) + L) = (\alpha(x,y)\mu(xy)+L),
\]
and that the set $\{\mu(g)+L \mid g \in G\}$ is in one-to-one correspondence
with $G$. This will establish the result.

Since $\{\mu(g) \mid g \in G\}$ is a transversal for $A$ in $H$, we have
a direct sum decomposition of $FA$-modules
\[
\F H = \bigoplus_{g \in G} \F A\,\mu(g).
\]
Consequently,
$L =  I  \cdot \F H= \bigoplus_{g \in G} I\,\mu(g).$
It follows that $\mu(g_1) \equiv \mu(g_2) \pmod{L}$ implies $g_1=g_2$, and
that if
$\sum_{g \in G} \lambda_g \mu(g) \in L,
\qquad \lambda_g \in F,$
then all $\lambda_g=0$. Hence the set
$\{\mu(g)+L \mid g \in G\}$ is linearly independent and in one-to-one
correspondence with $G$. 
Define
$\psi: \F H/L \to \F^{\alpha}G$
by $\psi(\mu(g)+L)=u_g$ and extend it $\F$-linearly.
Now fix $h \in H$, say $h = a \mu(g)$ for some $a \in A$ and $g \in G$.
Since for all $a \in A$,
$a \equiv \chi(a) \pmod{I},$
we obtain
\[
\psi(h + L) = \psi\big(\chi(a)\,(\mu(g)+L)\big)=\chi(a)\,u_g.
\]
Finally, for $x,y \in G$,
\begin{eqnarray*}
\psi\big((\mu(x)+L)(\mu(y)+L)\big)& = & \psi(\mu(x)\mu(y) + L)= \psi\!\left(\mu(x)\mu(y)\mu(xy)^{-1}\mu(xy) + L\right)\\
&=& \chi(\mu(x)\mu(y)\mu(xy)^{-1})u_{xy}=\alpha(x,y)\,u_{xy}.
\end{eqnarray*}
Therefore $\psi$ is an $\F$-algebra isomorphism.

Conversely, suppose that a twisted group algebra $\F^{\alpha}G$ is given.
Define
\[
A=\{\, \lambda u_1 \mid \lambda \in \F^{\times} \,\}
\quad\text{and}\quad
H=\{\, \lambda u_g \mid \lambda \in \F^{\times},\ g \in G \,\},
\]
with multiplication defined by
$(\lambda u_g) ( \lambda' u_h)=\lambda\lambda'\alpha(g,h)u_{gh}.$
It follows easily that $H$ is a group, that $A$ is a central subgroup
of $H$, and that the map
\[
f : H \longrightarrow G, \qquad f(\lambda u_g)=g,
\]
is a surjective homomorphism with kernel $A$.
Define $\chi \in \Hom(A,\F^{\times})$ by
$\chi(\lambda u_1)=\lambda,$
and define a map
$\mu : G \longrightarrow H, \qquad \mu(g)=u_g.$
Then $\mu$ is a section of $f$. For all $x,y \in G$, we have
\[
\chi\!\left(\mu(x)\mu(y)\mu(xy)^{-1}\right)
=\chi\!\left(u_xu_yu_{xy}^{-1}\right)
= \chi\!\left(\alpha(x,y)u_1\right)
= \alpha(x,y).
\]
Thus $[\alpha]=\Tra(\chi)$ under the
transgression map
$\Tra: \Hom(A,\F^{\times}) \longrightarrow H^{2}(G,\F^{\times}).$
Applying the first part of the theorem, we deduce that
\[
\F^{\alpha}G \cong \F H / \F H \cdot I.
\]
This completes the proof.

\end{proof}
We next exhibit an intimate relation between group algebras of central
group extensions and twisted group algebras.

\begin{theorem}
Let $A$ be a finite abelian group of exponent $n$ and
\[
1 \longrightarrow A \longrightarrow H \longrightarrow G \longrightarrow 1
\]
be a central group extension, and let $\F$ be a field containing a
primitive $n$th root of unity. For any
$\chi \in \widehat{A}=\Hom(A,\F^{\times}),$
let $\alpha_{\chi}$ be the image of $\chi$ under the transgression map $\Tra:\Hom(A,\F^{\times}) \longrightarrow H^{2}(G,\F^{\times}).$
Then there is an $\F$-algebra isomorphism
\[
\F H \cong \bigoplus_{\chi \in \widehat{A}} \F^{\alpha_{\chi}}G.
\]
\end{theorem}
\begin{proof}
For any $\chi \in \widehat{A}$, denote by $I_{\chi}$ the kernel of the
$\F$-algebra homomorphism
$\F A \longrightarrow \F$
induced by $\chi$. 
Set
$L_{\chi} = \F H \cdot I_{\chi}.$
We have
$\F H / L_{\chi} \cong \F^{\alpha_{\chi}}G.$
Consider the natural homomorphism induced by these quotient maps:
\[
\pi : \F H \longrightarrow \bigoplus_{\chi \in \widehat{A}} \F^{\alpha_{\chi}}G.
\]
Then
$\ker \pi = \bigcap_{\chi \in \widehat{A}} L_{\chi}.$
We claim that $\ker \pi = 0$. If this holds, then the result follows by
comparing $\F$-dimensions in both sides.
To prove the claim, fix a section
$\mu : G \longrightarrow H$
of the projection $H \to G$. Then, for each $\chi \in \widehat{A}$, we
may choose a cocycle $\alpha_{\chi}$ defined by
$\alpha_{\chi}(x,y)
= \chi\!\left(\mu(x)\mu(y)\mu(xy)^{-1}\right),
\qquad x,y \in G.$
As shown in the proof of previous Theorem, this implies that
$L_{\chi} = \bigoplus_{g \in G} I_{\chi} \mu(g)
\qquad \text{for all } \chi \in \widehat{A}.$
Consequently,
$\bigcap_{\chi \in \widehat{A}} L_{\chi}
= \bigoplus_{g \in G}
\left(\bigcap_{\chi \in \widehat{A}} I_{\chi}\right) \mu(g).$
Now we claim that $\bigcap_{\chi \in \widehat{A}} I_{\chi}=0$. The result then follows immediately.

Since $\F$ contains a primitive $n$-th root of unity,
the characteristic of $\F$ does not divide $|A|$, and hence $\F A$ is semisimple.  Moreover, all irreducible (linear) $\F$-representations of
$A$ are one-dimensional. Therefore, 
\[
\F A=\bigoplus_{\chi \in \hat{A}} F_\chi, \text{ where } F_\chi=\langle e_\chi \rangle \cong \F, 
\]
such that for any 
$x=\sum_{a \in A}c_a a \in \F A, ~~x.e_\chi=\big(\sum_{a \in A} c_a a \big). e_\chi=\big(\sum_{a \in A}c_a \chi(a)\big) . e_\chi.$
If $x \in \bigcap_{\chi \in \widehat{A}} I_{\chi}$, then $ \sum_{a \in A}c_a \chi(a)=0 \implies x. e_\chi=0.$
Then $x=x.1=x.\sum_{\chi \in \hat{A}, \lambda_\chi \in \F} \lambda_\chi e_\chi=\sum_{\chi \in \hat{A}, \lambda_\chi \in \F} \lambda_\chi (x. e_\chi)=0.$
Thus,
$\bigcap_{\chi \in \widehat{A}} I_{\chi} = 0.$

\end{proof}
\begin{question}
For an arbitrary finite group \(G\), does there always exist a group \(H\) fitting into a central extension
\[
1 \longrightarrow A \longrightarrow H \longrightarrow G \longrightarrow 1
\]
satisfying the hypotheses of the above theorem?
\end{question} 
The answer is affirmative when \(\mathbb{F} = \mathbb{C}\). In this case, \(H\) is a representation group of \(G\), as discussed in the previous section.

\begin{example}\label{example_abelian1}
Let
$G=\mathbb{Z}/2\mathbb{Z}\times\mathbb{Z}/2\mathbb{Z}$
and let
$H=D_8=\langle r,s \mid r^4=1,\ s^2=1,\ srs=r^{-1}\rangle$
be the dihedral group of order $8$.

\begin{itemize}
\item
The center of $D_8$ is
$Z(D_8)=\langle r^2\rangle \cong \mathbb{Z}/2\mathbb{Z}.$

\item
The quotient of $D_8$ by its center is
$D_8/Z(D_8)\;\cong\;\mathbb{Z}/2\mathbb{Z}\times\mathbb{Z}/2\mathbb{Z}=G.$

\item
Thus we obtain a central extension
\[
1 \longrightarrow \mathbb{Z}/2\mathbb{Z}
\longrightarrow D_8
\longrightarrow \mathbb{Z}/2\mathbb{Z}\times\mathbb{Z}/2\mathbb{Z}
\longrightarrow 1.
\]

\item
Check that the corresponding  transgression map
$\Tra :
\Hom(\mathbb{Z}/2\mathbb{Z},\C^\times)
\longrightarrow
H^2(G,\C^\times)$
is an isomorphism.

\item
For each character $\chi \in \Hom(\mathbb{Z}/2\mathbb{Z},\C^\times)$,
let $\alpha_\chi \in H^2(G,\C^\times)$ be its image under the transgression map.

\item
By the above result, there is a
$\C$-algebra isomorphism
$$\C D_8 \;\cong\;
\bigoplus_{\chi \in \Hom(\mathbb{Z}/2\mathbb{Z},\C^\times)}
\C^{\alpha_\chi}G \cong \bigoplus_{[\alpha] \in H^2(G,\C^\times)}
\C^{\alpha}G.$$
\end{itemize}

Therefore, the study of projective representations of
\(\mathbb{Z}/2\mathbb{Z}\times\mathbb{Z}/2\mathbb{Z}\)
is reduced to the study of linear representations of the dihedral group
$D_8$.
\end{example}

\subsection{Abelian groups}
We have already discussed the irreducible projective representations of $\mathbb{Z}/p\mathbb{Z} \times \mathbb{Z}/p\mathbb{Z}$ in Example~\ref{example_abelian}. A comprehensive study of the projective representations of finite abelian groups can be found in \cite[Chapter~8]{Karpilovsky4}.

\subsection{Projective representations of Dihedral groups}
In this section, we determine all irreducible projective representations of the dihedral group $D_n$ of order $2n$, defined by
\[
D_n = \langle a,b \mid a^n = 1,\; b^2 = 1,\; bab^{-1} = a^{-1} \rangle.
\]
Define a map \(\alpha : D_n \times D_n \to \mathbb{C}^\times\) by
$\alpha(a^i, a^j b^k) = 1, ~
\alpha(a^i b, a^j b^k) = \zeta_n^{\,j},$
where \(\zeta_n = e^{2\pi i/n}\).
Assume that \(n\) is even. For each \(r \in \{1,2,\ldots,n/2\}\), define
\[
A_r =
\begin{pmatrix}
\zeta_n^{\,r} & 0 \\
0 & \zeta_n^{\,1-r}
\end{pmatrix},
\qquad
B_r =
\begin{pmatrix}
0 & 1 \\
1 & 0
\end{pmatrix}.
\]
Let \(\rho_r : D_n \to GL(2,\mathbb{C})\) be defined by
$\rho_r(a^i b^j) = A_r^{\,i} B_r^{\,j}.$

\begin{theorem}[Theorem 3.7.3 of \cite{Karpilovsky1}]
\begin{enumerate}\label{thm:5.15}
The projective representations of $D_n$ are described below.
\item If \(n\) is odd, then every projective representation of \(D_n\) is projectively equivalent to a linear representation.

\item Suppose that \(n\) is even. Then \(\alpha \in Z^2(D_n,\mathbb{C}^\times)\) is non-trivial, and the following properties hold:
\begin{enumerate}
\item The representations
\[
\rho_1, \rho_2, \ldots, \rho_{n/2}
\]
are pairwise linearly inequivalent irreducible \(\alpha\)-representations of \(D_n\).

\item There exist exactly \(n/2\) \(\alpha\)-regular conjugacy classes of \(D_n\), namely
\[
\{1\},\ \{a,a^{-1}\},\ \{a^2,a^{-2}\},\ \ldots,\ \{a^{n/2-1},a^{-(n/2-1)}\}.
\]


\item Every irreducible projective representation of \(D_n\) is either projectively equivalent to a linear representation or projectively equivalent to \(\rho_i\) for some \(i\).
\end{enumerate}

\item For any \(\beta \in Z^2(D_n,\mathbb{C}^\times)\), either
$\mathbb{C}^\beta D_n \cong \mathbb{C}D_n,$
or \(n\) is even and
$\mathbb{C}^\beta D_n \cong \mathbb{C}^\alpha D_n.$
\end{enumerate}
\end{theorem}

\subsection{Heisenberg groups and their \(t\)-variants}
In the presentations of groups
the relations of the form \([x,y]=1\) for generators \(x\) and \(y\) are omitted in the presentation of a group.
 The \(t\)-variants of the Heisenberg groups, denoted by
\(H^{t}_{2n+1}(R)\), are defined as follows.

Let \(R\) be a commutative ring with identity and let \(t \in R\). Define the group
\(H^{t}_{2n+1}(R)\) to be the set \(R \oplus R^{n} \oplus R^{n}\) with multiplication given by
\[
(a,b_1,\ldots,b_n,c_1,\ldots,c_n)
(a',b'_1,\ldots,b'_n,c'_1,\ldots,c'_n)
\]
\[
=\Bigl(
a+a' + t\sum_{i=1}^{n} b'_i c_i,\;
b_1+b'_1,\ldots,b_n+b'_n,\;
c_1+c'_1,\ldots,c_n+c'_n
\Bigr).
\]

For \(t=1\), we recover the classical Heisenberg group.

In the following, we describe the Schur multipliers and projective representations of the discrete Heisenberg groups and their t-variants over cyclic rings (see \cite{PS} for details).
\begin{theorem}
For \(n>1\), every irreducible projective representation of
\(H^{t}_{2n+1}(R)\) is obtained from an irreducible projective
representation of the abelian group
\[
R^{2n} \oplus R/tR
\]
via inflation.
\end{theorem}

\begin{theorem}
\label{thm:schur-heisenberg}
\begin{enumerate}
    \item[(i)] For $n>1$,
    \[
    H^{2}\!\left(H^{t}_{2n+1}(\mathbb{Z}/r\mathbb{Z}),\mathbb{C}^{\times}\right)
    \cong
    \begin{cases}
    (\mathbb{Z}/r\mathbb{Z})^{\,2n^{2}-n-1}
    \times
    (\mathbb{Z}/t\mathbb{Z})^{\,2n+1},
    & \text{if } r\in \mathbb{N},
    \\[1ex]
    (\mathbb{C}^{\times})^{\,2n^{2}-n-1}
    \times
    (\mathbb{Z}/t\mathbb{Z})^{\,2n},
    & \text{if } r=0.
    \end{cases}
    \]

    \item[(ii)] For
    $r\in (2\mathbb{N}+1)\cup\{0\},$
    \[
    H^{2}\!\left(H^{t}_{3}(\mathbb{Z}/r\mathbb{Z}),\mathbb{C}^{\times}\right)
    \cong
    \begin{cases}
    (\mathbb{Z}/r\mathbb{Z})^{2}\times \mathbb{Z}/t\mathbb{Z},
    & \text{if } r\in 2\mathbb{N}+1,
    \\[1ex]
    (\mathbb{C}^{\times})^{2},
    & \text{if } r=0.
    \end{cases}
    \]
\end{enumerate}
\end{theorem}

For \(r \in \mathbb{N} \cup \{0\}\), define the group \(H(r,t)\) by
\[
H(r,t)
=
\left\langle x,y,z \;\middle|\;
[x,y]=z^{\,t},\;
[x,z]=z_1,\;
[y,z]=z_2,\;
x^{r}=y^{r}=z^{rt}=1
\right\rangle.
\]

\begin{theorem}\label{thm:1.2}
Let \(r \in (2\mathbb{N}+1) \cup \{0\}\) and let \(t \mid r\).
Then the group \(H(r,t)\) is a representation group of \(H^{t}_{3}(\mathbb{Z}/r\mathbb{Z})\).
\end{theorem}

In \cite{PSN}, we also studied the projective representations of the Heisenberg groups over unital rings of order $p^2$ and classified the corresponding degenerate and non-degenerate $2$-cocycles. This naturally leads to the following question.
\begin{question}
Classify the irreducible projective representations of Heisenberg groups over finite unital rings of order $p^n$, where $n \geq 2$.
\end{question}

\subsection{Projective representations of direct product of groups} We now discuss the projective representations of direct products of groups. Although several results are known, a complete description is still unknown. The results presented in this section are taken from \cite[Chapter 3, Section 3.6, 3.7]{Karpilovsky3}.

Let $V$ and $W$ be vector spaces over a field $\F$. Suppose $f \in \End(V)$ and $g \in \End(W)$. The tensor product of $f$ and $g$ is  $f \otimes g \in \End(V \otimes W)$ defined on simple tensors by $(f \otimes g)(v \otimes w)=f(v)\otimes g(w)$ for all $v\in V$ and $w\in W$, and extended linearly to all of $V\otimes W$. 

\begin{lemma}\label{lem:tensor-algebra-hom}
Let \(f \colon A \to \End(V)\) and \(g \colon B \to \End(W)\) be algebra homomorphisms.
Then:
\begin{enumerate}
\item The map
\[
f \otimes g \colon A \otimes B \to \End(V \otimes W)
\]
is an algebra homomorphism.
\item If \(V\) and \(W\) are \(A\) and \(B\)-modules respectively, then
\(V \otimes W\) is naturally an \(A \otimes B\)-module.
\end{enumerate}
\end{lemma}
Let $G$ and $H$ be groups, and let
$\alpha \in Z^{2}(G,F^{\times})$ and
$\beta \in Z^{2}(H,F^{\times})$.
Define the map
\[
\alpha \times \beta :
(G \times H)\times (G \times H)\longrightarrow F^{\times}
\]
by
\[
(\alpha \times \beta)\bigl((g_{1},h_{1}),(g_{2},h_{2})\bigr)
=
\alpha(g_{1},g_{2})\beta(h_{1},h_{2}),
\]
for all $g_{1},g_{2}\in G$ and $h_{1},h_{2}\in H$.
It is straightforward to verify that
$\alpha\times\beta\in Z^{2}(G\times H,F^{\times})$.

Suppose that $V$ is an $\F^{\alpha}G$-module and $W$ is an
$\F^{\beta}H$-module. The \emph{outer tensor product}
$V\#W$ is defined to be the
$\F^{\alpha\times\beta}(G\times H)$-module whose underlying vector
space is $V\otimes_{F}W$, with the module action given by
\[
(g,h)(v\otimes w)
=
(gv)\otimes(hw),
\]
for all $g\in G$, $h\in H$, $v\in V$, and $w\in W$,
and extended by linearity to
$F^{\alpha\times\beta}(G\times H)$ and
$V\otimes_{F}W$.

If $P_{1}$ and $P_{2}$ are the
$\alpha$ and $\beta$-representations afforded by
$V$ and $W$, respectively, then the outer tensor product
$V\#W$ affords the
$\alpha\times\beta$-representation
$P_{1}\#P_{2}$ of $G\times H$, where
\[
(P_{1}\#P_{2})(g,h)
=
P_{1}(g)\otimes P_{2}(h),
\qquad
g\in G,\; h\in H.
\]
The notions of outer and inner tensor products are related as follows.
Let $P_{1}$ and $P_{2}$ be
$\alpha$ and $\beta$-representations of $G$, respectively.
Then, for every $g\in G$,
\[
(P_{1}\#P_{2})(g,g)
=
P_{1}(g)\otimes P_{2}(g)
=
(P_{1}\otimes P_{2})(g).
\]
Hence, the inner tensor product is precisely the restriction of the
outer tensor product to the diagonal subgroup
$\Delta(G)=\{(g,g)\mid g\in G\}$
of $G\times G$.
A further comparison between the outer and inner tensor products is
provided by the following result.
\begin{lemma}
    Let \(G\) and \(H\) be groups, and let \(\alpha \in Z^{2}(G,\C^{\times})\) and
\(\beta \in Z^{2}(H,\C^{\times})\). Then
\[
\C^{\alpha}G \otimes_{\C} \C^{\beta}H \;\cong\; \C^{\alpha \times \beta}(G \times H) \text{  as $\C$-algebras}.
\]
\end{lemma}
\begin{theorem}\label{proj_directproduct}
Let $G$ and $H$ be groups, let $\F$ be an algebraically closed field, and let
$\alpha \in Z^{2}(G,\F^{\times})$ and $\beta \in Z^{2}(H,\F^{\times})$.
Then, up to linear equivalence, every irreducible
$\alpha \times \beta$-representation of $G \times H$ can be uniquely
expressed as an outer tensor product
\[
P_{1}\,\#\,P_{2},
\]
where $P_{1}$ is an irreducible $\alpha$-representation of $G$ and
$P_{2}$ is an irreducible $\beta$-representation of $H$.
Furthermore, if $|G|$ and $|H|$ are coprime, then every irreducible
projective representation of $G \times H$ is projectively equivalent
to one that can be uniquely expressed in the foregoing manner.
\end{theorem}

By Theorem~\ref{directproduct}, every cohomology class in
$\mathrm{H}^2(G \times H,\mathbb{C}^{\times})$ has a representative of the form
$\alpha \times \beta \times f$, where
$[\alpha] \in \mathrm{H}^2(G,\mathbb{C}^{\times})$,
$[\beta] \in \mathrm{H}^2(H,\mathbb{C}^{\times})$, and
$f \in \mathrm{Hom}(G/G' \otimes H/H', \mathbb{C}^{\times})$. More precisely,
\[
(\alpha \times \beta \times f)(g_{1}h_{1},\,g_{2}h_{2})
=
\alpha(g_{1},g_{2})\,
\beta(h_{1},h_{2})\,
f(\overline{g_{1}},\overline{h_{2}}),
\]
for all $g_{1},g_{2}\in G$ and $h_{1},h_{2}\in H$.
By Theorem~\ref{proj_directproduct}, the irreducible
$(\alpha \times \beta)$-projective representations of $G \times H$ are completely described. This naturally leads to the following open problem.
\begin{question}
Describe or construct the elements of
$\Irr^{\alpha \times \beta \times f}(G \times H)$
when $f \neq 1$.
\end{question}
 
\subsection{Over other fields $\mathbb F$}
  The study of linear representations over fields other than $\mathbb{C}$ is, in general, considerably more complicated than over the complex numbers. The same phenomenon occurs in the theory of projective representations.
Although projective representations can be defined over an arbitrary field $\mathbb{F}$, the second cohomology group
\[
H^2(G,\mathbb{F}^\times)
\]
plays a fundamental role in their study. When $\mathbb{F}=\mathbb{C}$ and $G$ is finite, this group is finite, and the theory of representation groups is well developed. However, over a general field $\mathbb{F}$, the group $H^2(G,\mathbb{F}^\times)$ may be infinite. Consequently, the notion of a representation group, as defined here, is no longer suitable in general, and many of the results valid over $\mathbb{C}$ do not extend directly to arbitrary fields.
\begin{question}
    How can the projective representations of a finite group $G$ be studied over an arbitrary field $\mathbb{F}$? 
    \end{question}
    \begin{question}In particular, is there a suitable analogue of the representation group that can be used when $H^2(G,\mathbb{F}^\times)$ is infinite?
\end{question}

\subsection{Twisted Group ring isomorphism problem}
Recall the notion of twisted group algebras introduced earlier. As discussed in the previous section, twisted group algebras play a fundamental role in the study of projective representations of finite groups.
The \emph{twisted group ring isomorphism problem} (TGRIP) was introduced by Margolis and Schnabel \cite{MargolisSchnabel}. For finite groups $G$ and $H$, one writes $G\sim_R H$ if there exists an isomorphism $\phi:H^{2}(G,R^{\times})\to H^{2}(H,R^{\times})$ such that $R^{\alpha}G\cong R^{\phi(\alpha)}H$ for every $[\alpha]\in H^{2}(G,R^{\times})$. The TGRIP asks for a classification of finite groups up to this equivalence relation.

Margolis and Schnabel \cite{MargolisSchnabel} solved the TGRIP over $\mathbb{C}$ for finite abelian groups, certain groups of central type, and groups of orders $p^{4}$ and $p^{2}q^{2}$, where $p$ and $q$ are prime numbers. Subsequently,  \cite{KaurKaurSingla} studied the problem for finite non-abelian $p$-groups with prescribed Schur multipliers. The TGRIP over arbitrary fields has also been investigated in \cite{MargolisSchnabel2020, MargolisSchnabel2023, JanssensJespersSchnabel2022}.
More recently, \cite{HKS} studied the TGRIP for direct and central products of finite groups and established criteria that reduce the problem for a group to the corresponding problem for certain associated quotient groups. As an application, the authors completely resolved the TGRIP for extraspecial $p$-groups and for all but five groups of order $p^{5}$, where $p\ge 5$ is a prime.

\begin{question} 
Several interesting problems remain open in this direction.
\begin{enumerate}
    \item Investigate the TGRIP for semidirect, direct, and central products of finite groups.
    
    \item Study the relationship between the TGRIP and isoclinism of finite groups.
    
    \item Identify group-theoretic invariants preserved under twisted group algebra isomorphisms.
    
    \item Determine classes of finite groups that are uniquely determined by their twisted group algebras.
    
    \item Classify finite groups satisfying $G\sim_R H$ for various fields $R$, particularly for finite fields and number fields.
    
    \item Investigate the TGRIP for finite nilpotent groups and finite solvable groups.
    
    \item Determine whether the Schur multiplier or other cohomological invariants can be recovered from the collection of twisted group algebras.
    
    \item Study the behavior of the TGRIP under group extensions and quotient groups.
    
    \item Develop computational methods and GAP algorithms to decide whether two finite groups are related under the TGRIP.
    
    \item Investigate the connections between the TGRIP and the ordinary group ring isomorphism problem.

\end{enumerate}
\end{question}

\bigskip

The material presented here is based on the following classical and modern sources:

\end{document}